\documentclass[colorlinks]{mpi2015-cscpreprint}
\usepackage[american]{babel}
\usepackage{graphicx}
\usepackage{caption}
\usepackage{booktabs}
\usepackage{url}
\usepackage{xurl}
\usepackage[section]{placeins}
\usepackage{amssymb,amsthm,mathtools}
\usepackage{textcomp}
\usepackage{algorithm,algpseudocode}
\AtBeginDocument{%
  \theoremstyle{plain}
  \newtheorem{theorem}{Theorem}[section]
  \newtheorem{lemma}[theorem]{Lemma}
  \newtheorem{proposition}[theorem]{Proposition}

  \theoremstyle{definition}
  
  \theoremstyle{remark}
  
  \AddToHook{env/lemma/begin}{\crefalias{theorem}{lemma}}
  \AddToHook{env/proposition/begin}{\crefalias{theorem}{proposition}}
  \AddToHook{env/corollary/begin}{\crefalias{theorem}{corollary}}
  \AddToHook{env/definition/begin}{\crefalias{theorem}{definition}}
  \AddToHook{env/remark/begin}{\crefalias{theorem}{remark}}
}
\makeatletter
\providecommand*{\theHALG@line}{}
\renewcommand*{\theHALG@line}{\thealgorithm.\arabic{ALG@line}}
\AtBeginDocument{%
  \g@addto@macro\ALG@beginalgorithmic{\def\@currentcounter{ALG@line}}%
  \crefalias{ALG@line}{line}%
  \crefrangeformat{line}{lines~#3#1#4--#5#2#6}}
\makeatother
\algnewcommand{\IIf}[1]{\State\algorithmicif\ #1\ \algorithmicthen}
\algnewcommand{\EndIIf}{\unskip\ \algorithmicend\ \algorithmicif}
\newcommand{\R}{\mathbb R}
\newcommand{\diag}{\operatorname{diag}}
\newcommand{\rank}{\operatorname{rank}}
\newcommand{\range}{\operatorname{range}}
\newcommand{\F}{\mathrm F}
\makeatletter
\DeclareRobustCommand{\bsqrmp}{\texorpdfstring{\textup{BSQR}{\ifx\f@series\bfdefault\boldmath\fi\ensuremath{\mp}}\textup{2}}{BSQR-+2}}
\makeatother
\DeclareMathOperator*{\argmin}{arg\,min}
\DeclareMathOperator*{\argmax}{arg\,max}

\begin{document}
\title{A new pivoting algorithm for submatrix selection with improved guarantees}
\author[$\ast$]{Bonan Sun}
\affil[$\ast$]{Max Planck Institute for Dynamics of Complex Technical Systems, Sandtorstr.~1, D-39106 Magdeburg, Germany.\authorcr%
  \email{bsun@mpi-magdeburg.mpg.de}, \orcid{0009-0002-2761-0661}}
\shorttitle{A new pivoting algorithm for submatrix selection}
\shortauthor{B. Sun}
\shortdate{}
\abstract{%
  Given a real $n \times k$ matrix with $n \ge k$ and orthonormal columns, we consider the problem of selecting a square submatrix of size $k \times k$ whose inverse has small spectral and Frobenius norms.
  Recent analyses show that a pivoted QR strategy due to Bischof and Stewart (BSQR) attains the classical bounds for maximum-volume submatrices in both norms in $\mathcal O(nk^2)$ operations.
  We first show that a refined analysis of BSQR yields a sharper spectral-norm bound.
  We then introduce \bsqrmp{}, a new deterministic algorithm that performs $k - 2$ steps of BSQR and selects the final two rows jointly, improving both classical bounds at the same $\mathcal O(nk^2)$ cost.
  Finally, we apply \bsqrmp{} to column subset selection, discrete empirical interpolation, strong rank-revealing QR, and low-rank approximation, obtaining new algorithms whose bounds match or improve upon the best known results in several of these problems.
  }
\novelty{%
  We sharpen the spectral-norm bound for Bischof--Stewart pivoted QR without modifying the algorithm.
  By changing only its final two pivots, we further reduce the bounds on both squared inverse norms by
  $(n - k) / 2 - 1$ for $3 \le k \le n / 2$, while retaining the $\mathcal O(nk^2)$ complexity.
  }
\maketitle

\section{Introduction}

Let $U \in \R^{n \times k}$ with $n \ge k \ge 1$ have orthonormal columns, $U^\top U = I_k$, and write $U_I \in \R^{k \times k}$ for the row submatrix indexed by $I \subseteq \{1,\ldots,n\}$ with $|I| = k$.
Selecting a ``good'' submatrix $U_I$ in the sense that $U_I^{-1}$ has small norm is a fundamental problem in numerical linear algebra.
It arises in discrete empirical interpolation (DEIM)~\cite{ChaturantabutSorensen2010,DrmacGugercin2016,DrmacSaibaba2018,Saibaba2020,CortinovisKressner2026}, strong rank-revealing factorizations~\cite{HongPan1992,GuEisenstat1996,Damle2026}, column subset selection~\cite{GolubKlemaStewart1976,ChanHansen1992,GuEisenstat1996,BoutsidisMahoneyDrineas2009,BoutsidisDrineasMagdonIsmail2014,CaiXuXu2024,Osinsky2025,CortinovisKressner2026}, and CUR or cross approximation~\cite{GTZ1997theory,MahoneyDrineas2009,SorensenEmbree2016,OsinskyZamarashkin2018,MikhalevOseledets2018}.
See~\cite{Simons2026} for a recent overview of open questions on index selection and rank-revealing factorizations.

A classical approach is to select a maximum-volume submatrix~\cite{Knuth1985,GTZ1997theory,GTZ1997maxvol}, which maximizes $|\det U_I|$ over all index sets $I$ of size $k$ and satisfies the inverse-norm bounds
\begin{equation}\label{eq:classical-bound}
 \|U_I^{-1}\|_2 \le \sqrt{k(n - k) + 1}, \qquad
 \|U_I^{-1}\|_\F \le \sqrt{k(n - k + 1)}.
\end{equation}
Both bounds are sharp for maximum-volume submatrices, and computing an exact maximum-volume submatrix is NP-hard in general~\cite{Papadimitriou1984}.
Local volume-maximization methods based on row exchanges, such as strong rank-revealing QR~\cite{GuEisenstat1996} and the maxvol algorithm~\cite{Goreinov2010GoodSubmatrix}, guarantee the spectral-norm bound $\sqrt{1 + (1 + \varepsilon)^2 k(n - k)}$ for any swap tolerance $\varepsilon > 0$.
Standard greedy pivoting schemes without exchanges, such as Businger--Golub column-pivoted QR (QRCP)~\cite{BusingerGolub1965,GuEisenstat1996,DrmacGugercin2016} and LU with partial pivoting (LUPP)~\cite{ChaturantabutSorensen2010,SorensenEmbree2016,DrmacGugercin2016}, have worst-case bounds that grow exponentially in $k$.
Recent analyses~\cite{Osinsky2025,Damle2026} show that Bischof--Stewart pivoted QR (BSQR)~\cite{Bischof1990,Stewart1990}, a strategy from the 1990s that greedily minimizes the Frobenius norm of the pseudoinverse one row at a time, attains both bounds in \eqref{eq:classical-bound} in $\mathcal O(nk^2)$ operations without row exchanges.

Unlike for maximum-volume submatrices, however, the classical spectral-norm bound in \eqref{eq:classical-bound} is not tight for BSQR in general.
We first show in \Cref{thm:bsqr-refined} that a simple argument already sharpens the spectral-norm bound for BSQR without modifying the algorithm.
To improve both bounds further, we build on our previous work~\cite{Sun2026opt2} on the $k = 2$ case, which selects two rows of a real $n \times 2$ matrix with orthonormal columns in $\mathcal O(n)$ operations with the worst-case optimal spectral-norm bound $\sqrt{n}$ and the Frobenius-norm bound $\sqrt{3n / 2}$.
For $3 \le k \le n / 2$, stopping BSQR after $k - 2$ steps leaves a trailing block in the partial QR factorization with two orthonormal columns (see \eqref{eq:partial-qr-k-2}).
This naturally suggests selecting the final two pivots jointly using the worst-case optimal algorithm of~\cite{Sun2026opt2} (a related idea of replacing the final two QRCP pivots using $2 \times 2$ submatrices of the trailing block to increase the determinant was noted in~\cite[Remark~2.3]{DrmacGugercin2016}).
However, applying this algorithm directly to the trailing block ignores the $k - 2$ rows already selected.
We therefore assign weights to the candidate rows to account for their interaction with the previously selected rows.
We call this variant \bsqrmp{}, with $-2$ referring to the two greedy steps omitted and $+2$ to the two rows selected jointly.
For $k > n / 2$, we instead apply the same procedure to an orthonormal basis of $\range(U)^\perp$ and take the complementary indices (see \Cref{lem:duality}).
The resulting deterministic algorithm (\Cref{alg:optkrow}) satisfies the following guarantees.

\begin{theorem}\label{thm:main}
Let $1 \le k \le n$ and let $U \in \R^{n \times k}$ satisfy $U^\top U = I_k$.
In $\mathcal O(nk^2)$ operations, \bsqrmp{} (\Cref{alg:optkrow}) selects an index set $I \subseteq \{1,\ldots,n\}$ of size $k$ such that $U_I$ is invertible and satisfies the classical bounds \eqref{eq:classical-bound}.
Both bounds are sharp in the worst case for $k \in \{1, n - 1, n\}$.
In the nontrivial cases $2 \le k \le n - 2$, we have the following refined guarantees.
At $k = 2$, we obtain $\|U_I^{-1}\|_2 \le \sqrt{n}$ and $\|U_I^{-1}\|_\F \le \sqrt{3n / 2}$.
For all $3 \le k \le n - 2$, $U_I$ satisfies
\begin{equation}\label{eq:main-bound}
 \|U_I^{-1}\|_2 \le \sqrt{\Bigl(k - \frac{3}{2}\Bigr)(n - k) + 1 + \Bigl(2 - \frac{1}{k}\Bigr)\frac{n}{k}}, \quad
 \|U_I^{-1}\|_\F \le \sqrt{\Bigl(k - \frac{1}{2}\Bigr)(n - k) + k + 1}.
\end{equation}
When $n / 2 < k \le n - 2$, both bounds tighten strictly: the spectral-norm bound in \eqref{eq:main-bound} holds with $k$ replaced by $n - k$ for $k \le n - 3$ and becomes $\|U_I^{-1}\|_2 \le \sqrt{n}$ at $k = n - 2$, while the Frobenius-norm bound becomes $\|U_I^{-1}\|_\F \le \sqrt{k(n - k + 1/2) + 1}$.
\end{theorem}

The refined analysis of BSQR (\Cref{thm:bsqr-refined}) improves the spectral-norm bound alone without modifying the algorithm.
Changing only the final two pivots further reduces both squared inverse-norm bounds by $(n - k) / 2 - 1$, while preserving the $\mathcal O(nk^2)$ complexity.
This reduction holds for all $3 \le k \le n / 2$, and \bsqrmp{} strictly improves the classical spectral-norm bound in \eqref{eq:classical-bound} for every $2 \le k \le n - 2$ and the classical Frobenius-norm bound throughout the same range whenever $n \ge 5$ (with equality at $n = 4, k = 2$).
For ease of comparison, \Cref{tab:intro-bounds} lists simplified bounds on the squared inverse norms for $8 \le k \le n / 2$, obtained from \Cref{thm:bsqr-refined,thm:main} using $(2 - 1 / k)n / k < (n - k) / 2$.

\begin{table}[htb]
 \centering
 \caption{Simplified upper bounds on the squared inverse norms for $8 \le k \le n / 2$.}
 \label{tab:intro-bounds}
 \renewcommand{\arraystretch}{1.25}
 \begin{tabular}{@{}llll@{}}
  \toprule
  & & $\|U_I^{-1}\|_2^2$ & $\|U_I^{-1}\|_\F^2$ \\
  \midrule
  Classical bound & Eq.~\eqref{eq:classical-bound} & $k(n - k) + 1$ & $k(n - k) + k$ \\
  Refined BSQR & Thm.~\ref{thm:bsqr-refined} & $(k - 1/2)(n - k) + 1$ & $k(n - k) + k$ \\
  \bsqrmp{} & Thm.~\ref{thm:main} & $(k - 1)(n - k) + 1$ & $(k - 1/2)(n - k) + k + 1$ \\
  \bottomrule
 \end{tabular}
\end{table}

Our spectral-norm bounds are closely related to the Goreinov--Tyrtyshnikov--Zamarashkin (GTZ) conjecture~\cite{GTZ1997theory}, which asserts that every real matrix $U \in \R^{n \times k}$ with orthonormal columns admits a $k \times k$ submatrix satisfying $\|U_I^{-1}\|_2 \le \sqrt{n}$, independent of $k$.
The conjecture has been proved for $k = 2$ (and hence $k = n - 2$ by \Cref{lem:duality})~\cite{Nesterenko2024,SenguptaPautov2026,Nesterenko2026equality} and for $k = 3$ with $n = 6, 7$~\cite{AcevedoEtAl2026GTZ}, settling all $n \le 7$, while remaining open for $3 \le k \le n - 3$ with $n \ge 8$.
Interestingly, the conjecture fails in the complex case, where no bound of the form $C\sqrt{n}$ with a universal constant $C$ holds (see \href{https://github.com/ajt60gaibb/OpenProblemsInNLA/tree/main/randomized-and-low-rank-approximation/RA-18}{Problem~RA-18} in~\cite{Townsend2026openproblems}).
\bsqrmp{} recovers the sharp $\sqrt{n}$ GTZ bound at $k = 2$ and $k = n - 2$ while retaining the $\sqrt{k(n - k)}$ scaling for larger $\min\{k, n - k\}$.
Building on the weighted two-row result of~\cite{Sun2026opt2}, constructive spectral-norm bounds of the form $C_k\sqrt{n}$ were also recently obtained for $3 \le k \le 6$ (and their complements) in~\cite{Petkov2026}.
Improvements over the classical spectral-norm bound $\sqrt{k(n - k) + 1}$ can also be obtained via the method of interlacing polynomials~\cite{MarcusSpielmanSrivastava2022,Xu2025}, which yields explicit polynomial-time guarantees~\cite{Xu2025} at a higher computational cost than $\mathcal O(nk^2)$.

The rest of the paper is organized as follows.
In \Cref{sec:prelim}, we review the streaming two-row algorithm of~\cite{Sun2026opt2} and BSQR, and establish the refined spectral-norm bound for BSQR (\Cref{thm:bsqr-refined}).
In \Cref{sec:hybrid}, we develop \bsqrmp{} and prove \Cref{thm:main}.
\Cref{sec:applications} develops applications of our results to column subset selection, DEIM, strong rank-revealing QR, and low-rank approximation.
For column subset selection, we study how singular value decay affects the comparison with Osinsky's algorithm~\cite{Osinsky2025} and adaptive randomized pivoting (ARP)~\cite{CortinovisKressner2026}.
For cross approximation, we combine \bsqrmp{} column selection with Osinsky's algorithm or ARP for row selection, obtaining sharpened spectral- and Frobenius-norm error bounds.
\Cref{sec:experiments} presents numerical experiments, and \Cref{sec:conclusions} concludes with open questions.

\section{Preliminaries and a refined bound for BSQR}
\label{sec:prelim}

As mentioned in the introduction, for $3 \le k \le n / 2$, our proposed \bsqrmp{} algorithm runs in two phases.
It first performs $k - 2$ steps of Bischof--Stewart pivoted QR (BSQR), leaving a trailing block (in the partial QR factorization) with two orthonormal columns.
It then selects two rows from this block using the streaming algorithm of~\cite{Sun2026opt2} with suitably chosen weights.
We begin with the two-row selection problem (\Cref{sec:opt2}) and then review BSQR and its partial QR form (\Cref{sec:bsqr}).
We further derive a refined spectral-norm bound for BSQR.

\subsection{Streaming selection of two rows}
\label{sec:opt2}

Given a real matrix $U \in \R^{n \times 2}$ ($n \ge 2$) with orthonormal columns, we seek a pair of indices $I = \{p, q\} \subseteq \{1,\ldots,n\}$ ($p < q$) such that $U_I$ is invertible and
\[
 \|U_I^{-1}\|_2 \le \sqrt{n}, \qquad
 \|U_I^{-1}\|_\F \le \sqrt{3n / 2}.
\]
The first bound is worst-case optimal for all $n \ge 3$~\cite{SenguptaPautov2026,Nesterenko2026equality}, and the second bound improves on the classical Frobenius-norm bound $\|U_I^{-1}\|_\F \le \sqrt{2(n - 1)}$ (see \eqref{eq:classical-bound}) for all $n \ge 5$.
In our previous work~\cite{Sun2026opt2}, we developed a single-pass streaming algorithm that finds such a pair in $\mathcal O(n)$ operations using $\mathcal O(1)$ auxiliary memory.
In fact, the algorithm solves a more general weighted version of the problem, which we recall below.

\begin{proposition}[Streaming selection of two rows, {\cite[Theorem~1.1 and Section~3]{Sun2026opt2}}]\label{prop:opt2}
Let $n \ge 2$, let $U \in \R^{n \times 2}$ satisfy $U^\top U = I_2$, and let $w_1,\ldots,w_n \in (0, 1)$ satisfy $\sum_{i=1}^n w_i \le 1$.
Then the streaming algorithm of~\cite{Sun2026opt2} (summarized in \Cref{alg:opt2row} below) selects a pair $I = \{p, q\} \subseteq \{1,\ldots,n\}$ ($p < q$) in $\mathcal O(n)$ operations and $\mathcal O(1)$ auxiliary memory such that $U_I$ is invertible and
\begin{equation}\label{eq:opt2-bound}
 \|U_I^{-1} W_I\|_2 \le 1, \qquad
 \|U_I^{-1} W_I\|_\F \le \sqrt{3 / 2}, \qquad
 W_I = \diag(\sqrt{w_p}, \sqrt{w_q}).
\end{equation}
\end{proposition}

Setting uniform weights $w_1 = \cdots = w_n = 1/n$ recovers the two bounds above.
The freedom to use nonuniform weights will be crucial in \Cref{sec:hybrid}.

The key idea behind the algorithm is to progressively eliminate rows until (at most) three rows remain.
At this point, we can find a pair satisfying \eqref{eq:opt2-bound} by exhaustive search over the (at most) three remaining rows.
Let $u_i^\top$ denote the $i$-th row of $U$ and set $\widetilde u_i = u_i / \sqrt{w_i}$.
The orthonormality of the columns of $U$ gives
\[
 \sum_{i=1}^n w_i \widetilde u_i \widetilde u_i^\top = I_2.
\]
Since the space of real symmetric $2 \times 2$ matrices has dimension three, any four matrices of the form $\widetilde u_i \widetilde u_i^\top$ are linearly dependent.
This allows us to adjust their weights so that at least one becomes zero, while preserving the weighted sum and keeping the total weight nonincreasing.
Applying this elimination step whenever four candidate rows are available yields the single-pass procedure summarized in \Cref{alg:opt2row}.
We refer to~\cite{Sun2026opt2} for the complete proof of \Cref{prop:opt2} and implementation details of \Cref{alg:opt2row}.

\begin{algorithm}[H]
 \caption{Streaming $2 \times 2$ row selection (\cite[Algorithm~1]{Sun2026opt2})}
 \label{alg:opt2row}
 \begin{algorithmic}[1]
  \Require Matrix $U \in \R^{n \times 2}$ ($n \ge 2$) with $U^\top U = I_2$, weights $w \in (0, 1)^n$ with $\sum_{i=1}^n w_i \le 1$
  \Ensure Index pair $I = \{p, q\}$ ($1 \le p < q \le n$) satisfying \eqref{eq:opt2-bound}
  \State $P \gets \emptyset$
  \For{$i = 1,\ldots,n$}
   \IIf{$u_i = 0$} \textbf{continue} \EndIIf
   \State $\widetilde u_i \gets u_i / \sqrt{w_i}$, \quad $\pi_i \gets w_i$, \quad $P \gets P \cup \{i\}$
   \If{$|P| = 4$}
    \State Find nonzero $(\gamma_j)_{j \in P}$ satisfying $\sum_{j \in P} \gamma_j \widetilde u_j \widetilde u_j^\top = 0$ and $\sum_{j \in P} \gamma_j \le 0$
    \State $\theta_* \gets \min_{j \in P : \gamma_j < 0} \pi_j / (-\gamma_j)$
    \State $\pi_j \gets \pi_j + \theta_* \gamma_j$ for all $j \in P$, and remove every $j \in P$ with $\pi_j = 0$ from $P$
   \EndIf
  \EndFor
  \State \Return a pair $I = \{p, q\} \subseteq P$ ($p < q$) with $U_I$ invertible satisfying \eqref{eq:opt2-bound}
 \end{algorithmic}
\end{algorithm}

\subsection{Bischof--Stewart pivoted QR}
\label{sec:bsqr}

We now return to matrices $U \in \R^{n \times k}$ ($n \ge k$) with $k$ orthonormal columns and review the Bischof--Stewart pivoting strategy~\cite{Bischof1990,Stewart1990}, which greedily selects one row at a time to minimize the Frobenius norm of the pseudoinverse of the selected submatrix.
Recent analyses~\cite{Osinsky2025,Damle2026} have established the classical bounds \eqref{eq:classical-bound} for this strategy.
In this subsection, we recall the BSQR algorithm and provide a self-contained derivation of the intermediate inverse-norm bounds in a slightly different form that will be convenient for our subsequent analysis and also yields a sharper spectral-norm bound for BSQR.

Let $u_1^\top,\ldots,u_n^\top \in \R^{1 \times k}$ denote the rows of $U$, and for any index set $I_\ell \subseteq \{1,\ldots,n\}$ we write $I_\ell^c = \{1,\ldots,n\} \setminus I_\ell$ for its complement.
Starting from $I_0 = \emptyset$, BSQR selects linearly independent rows sequentially by greedily minimizing the pseudoinverse Frobenius norm at each step $\ell = 0,\ldots,k - 1$:
\begin{equation}\label{eq:bsqr-def}
 j_{\ell+1} \in \argmin_{\substack{i \in I_\ell^c \\[2pt] \rank(U_{I_\ell \cup \{i\}}) = \ell + 1}} \|U_{I_\ell \cup \{i\}}^\dagger\|_\F, \qquad
 I_{\ell+1} = I_\ell \cup \{j_{\ell+1}\}.
\end{equation}
At $\ell = 0$, the rank condition reduces to $u_i \ne 0$ and $\|U_{\{i\}}^\dagger\|_\F = \|(u_i^\top)^\dagger\|_\F = \|u_i\|_2^{-1}$, so the first selected row has the largest Euclidean norm, coinciding with the first pivot of Businger--Golub pivoting (QRCP~\cite{BusingerGolub1965}).

Now fix $1 \le \ell \le k - 1$ and suppose $\ell$ linearly independent rows indexed by $I_\ell \subseteq \{1,\ldots,n\}$ ($|I_\ell| = \ell$) have already been selected, so that we wish to evaluate $\|U_{I_\ell \cup \{i\}}^\dagger\|_\F$ over $i \in I_\ell^c$ to select the next pivot.
To do this, we perform a partial QR factorization of $U^\top \in \R^{k \times n}$ with the pivots being $I_\ell$, yielding an orthogonal matrix $Q_\ell \in \R^{k \times k}$ and a column permutation $\Pi_\ell$ such that
\begin{equation}\label{eq:partial-qr}
 U^\top \Pi_\ell
 = Q_\ell \begin{bmatrix} R & R A^\top \\ 0 & B^\top \end{bmatrix},
\end{equation}
where $R \in \R^{\ell \times \ell}$ is invertible upper triangular (as the selected rows are linearly independent), $A \in \R^{(n-\ell) \times \ell}$ and $B \in \R^{(n-\ell) \times (k-\ell)}$.
Since $R$ is invertible, we can write the upper-right block as $R A^\top$, which will simplify some subsequent formulas.
The selected submatrix $U_{I_\ell}$ and for any candidate pivot $i \in I_\ell^c$ the submatrix $U_{I_\ell \cup \{i\}}$ are then given by
\[
 U_{I_\ell}^\top = Q_\ell \begin{bmatrix} R \\ 0 \end{bmatrix}, \qquad
 U_{I_\ell \cup \{i\}}^\top = Q_\ell \begin{bmatrix} R & R a_i \\ 0 & b_i \end{bmatrix},
\]
where $a_i^\top \in \R^{1 \times \ell}$ and $b_i^\top \in \R^{1 \times (k-\ell)}$ denote the rows of $A$ and $B$ indexed by $i \in I_\ell^c$.
We further denote the squared row norms of $A$ and $B$ by $\alpha_i = \|a_i\|_2^2$ and $\beta_i = \|b_i\|_2^2$ for $i \in I_\ell^c$.
Since $Q_\ell$ is orthogonal and $R$ is invertible, $\rank(U_{I_\ell \cup \{i\}}) = \ell + 1$ holds if and only if $b_i \ne 0$, or equivalently $\beta_i > 0$.
For any candidate pivot $i \in I_\ell^c$ with $\beta_i > 0$, taking pseudoinverses above directly gives
\[
 U_{I_\ell}^\dagger = Q_\ell \begin{bmatrix} R^{-\top} \\ 0 \end{bmatrix}, \qquad
 U_{I_\ell \cup \{i\}}^\dagger = Q_\ell \begin{bmatrix} R^{-\top} & 0 \\ -b_i a_i^\top / \beta_i & b_i / \beta_i \end{bmatrix},
\]
which gives the explicit formula for their Frobenius norms
\begin{equation}\label{eq:bsqr-update}
 \|U_{I_\ell}^\dagger\|_\F^2 = \|R^{-1}\|_\F^2, \qquad
 \|U_{I_\ell \cup \{i\}}^\dagger\|_\F^2
 = \|R^{-1}\|_\F^2 + \frac{\alpha_i \beta_i + \beta_i}{\beta_i^2}
 = \|U_{I_\ell}^\dagger\|_\F^2 + \frac{1 + \alpha_i}{\beta_i}.
\end{equation}
Therefore, the BSQR pivoting rule in \eqref{eq:bsqr-def} reads
\begin{equation}\label{eq:bsqr-rule}
 j_{\ell+1} \in \argmax_{i \in I_\ell^c} \frac{\beta_i}{1 + \alpha_i}, \qquad
 I_{\ell+1} = I_\ell \cup \{j_{\ell+1}\}.
\end{equation}
For comparison, QRCP~\cite{BusingerGolub1965} agrees with BSQR at step $1$, but for $\ell \ge 1$ maximizes $\beta_i$ alone, ignoring the denominator $1 + \alpha_i$ that penalizes rows strongly coupled to the rows already selected.
Updating $A$, $B$, and the squared row norms $\alpha_i$ and $\beta_i$ incrementally across steps takes $\mathcal O(nk)$ operations per step and $\mathcal O(nk^2)$ operations in total~\cite{Bischof1990,Stewart1990,Osinsky2025,Damle2026}.

To bound the inverse norms achieved by \eqref{eq:bsqr-rule}, denote $f_\ell = \|U_{I_\ell}^\dagger\|_\F^2$ for $1 \le \ell \le k$.
Because $\sum_{i=1}^n \|u_i\|_2^2 = \|U\|_\F^2 = k$ and $\|u_i\|_2^2 \le 1$ for every $i$, the first step together with \eqref{eq:bsqr-update} and \eqref{eq:bsqr-rule} gives
\[
 f_1 = \frac{1}{\max\limits_{1 \le i \le n} \|u_i\|_2^2} \in [1, n / k], \qquad
 f_{\ell+1} \le f_\ell + \frac{1 + \alpha_i}{\beta_i} \qquad \text{for } 1 \le \ell < k,\; i \in I_\ell^c,\; \beta_i > 0.
\]
Multiplying the inequality by $\beta_i$ (which also holds trivially when $\beta_i = 0$) and summing over $i \in I_\ell^c$ yields
\begin{equation}\label{eq:bsqr-step-sum}
 \Bigl(\sum_{i \in I_\ell^c} \beta_i\Bigr) (f_{\ell+1} - f_\ell) \le \sum_{i \in I_\ell^c} (1 + \alpha_i) \iff \|B\|_\F^2 (f_{\ell+1} - f_\ell) \le (n - \ell) + \|A\|_\F^2.
\end{equation}

Now we use the orthonormality of $U$ to compute the Frobenius norms $\|A\|_\F$ and $\|B\|_\F$.
Because $U^\top \Pi_\ell$ has orthonormal rows and $Q_\ell$ is orthogonal, the block matrix in \eqref{eq:partial-qr} also has orthonormal rows:
\[
 \begin{bmatrix} R & R A^\top \\ 0 & B^\top \end{bmatrix}
 \begin{bmatrix} R^\top & 0 \\ A R^\top & B \end{bmatrix}
 = \begin{bmatrix} R(I_\ell + A^\top A) R^\top & R A^\top B \\ B^\top A R^\top & B^\top B \end{bmatrix}
 = I_k,
\]
which reads as the block identities
\begin{equation}\label{eq:partial-qr-orth}
 I_\ell + A^\top A = (R^\top R)^{-1}, \qquad
 B^\top B = I_{k-\ell}, \qquad
  A^\top B = 0.
\end{equation}
Taking traces in \eqref{eq:partial-qr-orth} then gives
\[
 \|A\|_\F^2 = \|R^{-1}\|_\F^2 - \ell = f_\ell - \ell, \qquad
 \|B\|_\F^2 = k - \ell,
\]
where we used \eqref{eq:bsqr-update} for $\|R^{-1}\|_\F^2 = f_\ell$.
Plugging these quantities into \eqref{eq:bsqr-step-sum} and rearranging gives the telescoping inequality
\begin{equation}\label{eq:bsqr-recurrence}
 (k - \ell) f_{\ell+1} - (k - \ell + 1) f_\ell \le n - 2\ell, \qquad 1 \le \ell < k.
\end{equation}
Summing \eqref{eq:bsqr-recurrence} from $j = 1$ to $\ell - 1$ for any $1 \le \ell \le k$ cancels all intermediate terms and leaves
\[
 (k - \ell + 1) f_\ell - k f_1
 \le \sum_{j=1}^{\ell-1} (n - 2j)
 = (\ell - 1)(n - \ell).
\]
Dividing by $k - \ell + 1$ and using $f_1 \le n / k$ thus gives an upper bound for the squared Frobenius norm $f_\ell$ of the pseudoinverse of the $\ell \times k$ submatrix selected by BSQR.
For the spectral norm, since $\|U_{I_\ell}\|_2 \le \|U\|_2 = 1$, every singular value of $U_{I_\ell}^\dagger$ is at least $1$, so $\|U_{I_\ell}^\dagger\|_\F^2 \ge \|U_{I_\ell}^\dagger\|_2^2 + \ell - 1$ for every $1 \le \ell \le k$.
Retaining the dependence on $f_1$ gives the following refinement of the intermediate inverse-norm bounds in~\cite{Osinsky2025,Damle2026}, which will be useful both below and in \Cref{sec:hybrid}.

\begin{proposition}[Intermediate inverse-norm bounds for BSQR, cf.~{\cite{Osinsky2025,Damle2026}}]\label{prop:bsqr}
Let $U \in \R^{n \times k}$ ($n \ge k \ge 1$) satisfy $U^\top U = I_k$, set $f_1 = 1 / \max_{1 \le i \le n} \|u_i\|_2^2 \in [1, n / k]$, and let $I_1 \subset \cdots \subset I_k$ be index sets selected by the Bischof--Stewart pivoting rule in \eqref{eq:bsqr-def}.
Then for every $1 \le \ell \le k$, the submatrix $U_{I_\ell}$ has full row rank $\ell$ and satisfies
\[
 \|U_{I_\ell}^\dagger\|_2^2 + \ell - 1
 \le \|U_{I_\ell}^\dagger\|_\F^2
 \le \frac{(\ell - 1)(n - \ell) + k f_1}{k - \ell + 1}
 \le \frac{\ell(n - \ell + 1)}{k - \ell + 1}.
\]
In particular, at $\ell = k$, we get an invertible submatrix $U_{I_k}$ satisfying \eqref{eq:classical-bound}.
\end{proposition}

At $\ell = k$, the spectral-norm bound in \Cref{prop:bsqr} relies only on $\|U_{I_k}^{-1}\|_\F^2 \ge \|U_{I_k}^{-1}\|_2^2 + k - 1$.
We can in fact tighten it by a simple argument as follows.

\begin{theorem}[Refined spectral-norm bound for BSQR]\label{thm:bsqr-refined}
Let $U \in \R^{n \times k}$ ($n \ge k \ge 2$) satisfy $U^\top U = I_k$ and set $f_1 = 1 / \max_{1 \le i \le n} \|u_i\|_2^2 \in [1, n / k]$.
For any invertible $k \times k$ submatrix $U_I$,
\begin{equation}\label{eq:cauchy}
 \|U_I^{-1}\|_2^2 \le \|U_I^{-1}\|_\F^2 - \frac{(k - 1)^2}{k} f_1.
\end{equation}
In particular, for the submatrix $U_{I_k}$ selected by BSQR \eqref{eq:bsqr-def}, we have
\begin{equation}\label{eq:bsqr-refined}
 \|U_{I_k}^{-1}\|_2^2
 \le (k - 1)(n - k) + \Bigl(2 - \frac{1}{k}\Bigr)\frac{n}{k}.
\end{equation}
\end{theorem}
\begin{proof}
Let $\sigma_1 \ge \cdots \ge \sigma_k > 0$ be the singular values of $U_I$.
Since each row of $U_I$ has squared norm at most $1 / f_1$, we have $\|U_I\|_\F^2 \le k / f_1$.
By the Cauchy--Schwarz inequality,
\[
 \|U_I^{-1}\|_\F^2 - \|U_I^{-1}\|_2^2
 = \sum_{j=1}^{k-1} \frac{1}{\sigma_j^2}
 \ge \frac{(k - 1)^2}{\sum_{j=1}^{k-1} \sigma_j^2}
 \ge \frac{(k - 1)^2}{\|U_I\|_\F^2}
 \ge \frac{(k - 1)^2}{k} f_1,
\]
which yields \eqref{eq:cauchy}.
Inserting the first Frobenius-norm bound of \Cref{prop:bsqr} at $\ell = k$, namely $\|U_{I_k}^{-1}\|_\F^2 \le (k - 1)(n - k) + k f_1$, into \eqref{eq:cauchy} and using $f_1 \le n / k$ give
\[
 \begin{aligned}
  \|U_{I_k}^{-1}\|_2^2
  &\le (k - 1)(n - k) + \Bigl(k - \frac{(k - 1)^2}{k}\Bigr) f_1 \\
  &= (k - 1)(n - k) + \Bigl(2 - \frac{1}{k}\Bigr) f_1
   \le (k - 1)(n - k) + \Bigl(2 - \frac{1}{k}\Bigr)\frac{n}{k},
 \end{aligned}
\]
which proves \eqref{eq:bsqr-refined}.
\end{proof}

For $2 \le k \le n$, the upper bound in \eqref{eq:bsqr-refined} strictly improves on the classical spectral-norm bound $k(n - k) + 1$ if and only if $(n - k)(k - 1) > k$ (i.e., for all $2 \le k \le n - 2$ except for equality at $n = 4, k = 2$).
Note that \eqref{eq:cauchy} holds for any invertible $k \times k$ submatrix $U_I$, so it will also be useful for analyzing our method in \Cref{sec:hybrid}.

\section{The \bsqrmp{} algorithm}
\label{sec:hybrid}

We now present the construction of \bsqrmp{} (summarized in \Cref{alg:optkrow}), which replaces the final two greedy pivots of BSQR with two pivots selected by the streaming algorithm of \Cref{sec:opt2}.
For $3 \le k \le n / 2$, let $\ell = k - 2 \ge 1$ and $m = n - \ell = n - k + 2 \ge 5$.
After $\ell$ greedy steps of BSQR, the partial QR factorization \eqref{eq:partial-qr} takes the form
\begin{equation}\label{eq:partial-qr-k-2}
 U^\top \Pi_\ell = Q \begin{bmatrix} R & R A^\top \\ 0 & B^\top \end{bmatrix}, \qquad
 R \in \R^{\ell \times \ell}, \quad A \in \R^{m \times \ell}, \quad B \in \R^{m \times 2},
\end{equation}
where $Q = Q_\ell \in \R^{k \times k}$ is orthogonal.
By \Cref{prop:bsqr}, the selected submatrix $U_{I_{k-2}} \in \R^{(k-2) \times k}$ satisfies
\[
 \|U_{I_{k-2}}^\dagger\|_\F^2
 \le \frac{(k - 2)(n - k + 3)}{3}
 < \frac{1}{3}\,k(n - k + 1).
\]
Compared with BSQR's final bound $\|U_{I_k}^{-1}\|_\F^2 \le k(n - k + 1)$, the final two greedy steps at least triple the squared Frobenius-norm bound.
At the same time, the trailing block $B \in \R^{m \times 2}$ has two orthonormal columns by \eqref{eq:partial-qr-orth}, so we can apply the streaming algorithm of \Cref{sec:opt2}, which achieves the sharp $\sqrt{m}$ bound for $m \times 2$ matrices, to jointly select two rows from $B$ with hopefully better guarantees.
The most direct attempt is to apply \Cref{alg:opt2row} to $B$ with uniform weights.
To assess this approach, we first consider how the final two pivots affect the quality of the selected submatrix $U_I$.

\subsection{Choosing the final two pivots}
\label{sec:reduction}

Let the index set $J \subseteq I_\ell^c$ ($|J| = 2$) denote the final two pivots selected from the trailing block $B$ and set $I = I_\ell \cup J$.
By the partial QR factorization \eqref{eq:partial-qr-k-2}, we have
\begin{equation}\label{eq:UI-inv}
  U_I^\top = Q \begin{bmatrix} R & R A_J^\top \\ 0 & B_J^\top \end{bmatrix}
  \implies
  U_I^{-1} = Q \begin{bmatrix} R^{-\top} & 0 \\ -B_J^{-1} A_J & B_J^{-1} \end{bmatrix}
\end{equation}
when $B_J \in \R^{2 \times 2}$ is invertible.
The squared Frobenius norm of $U_I^{-1}$ is then given by
\begin{equation}\label{eq:frob-identity}
 \|U_I^{-1}\|_\F^2
 = \|R^{-1}\|_\F^2 + \bigl\|B_J^{-1}[-A_J,\; I_2]\bigr\|_\F^2
 = f + \|B_J^{-1}\|_\F^2 + \|B_J^{-1} A_J\|_\F^2,
\end{equation}
where $f = \|R^{-1}\|_\F^2$.
In fact, this can be viewed as the two-row analogue of the one-row Frobenius update \eqref{eq:bsqr-update} underlying BSQR.
The problem is now to control the increase $\|B_J^{-1}\|_\F^2 + \|B_J^{-1} A_J\|_\F^2$ caused by adding two rows simultaneously.

If we apply \Cref{alg:opt2row} to $B$ with uniform weights, then it returns a pair satisfying $\|B_J^{-1}\|_\F^2 \le 3 m / 2$ and $\|B_J^{-1}\|_2^2 \le m$ by \Cref{prop:opt2}.
Using $\|B_J^{-1} A_J\|_\F \le \|B_J^{-1}\|_2\,\|A_J\|_\F$ and recalling that $\alpha_i = \|a_i\|_2^2$ where $a_i^\top$ is the $i$-th row of $A$, we can bound $\|U_I^{-1}\|_\F^2$ in \eqref{eq:frob-identity} as
\[
 \|U_I^{-1}\|_\F^2
 \le f + \frac{3}{2} m + m\sum_{i \in J} \alpha_i.
\]
Applying \Cref{prop:bsqr} and taking the trace of the first identity in \eqref{eq:partial-qr-orth} at $\ell = k - 2$ give
\begin{equation}\label{eq:prefix-bounds}
 f \le \frac{(\ell - 1) m + k f_1}{3} \le \frac{\ell(m + 1)}{3}, \qquad
 \|A\|_\F^2 = \sum_{i \in I_\ell^c} \alpha_i = f - \ell.
\end{equation}
In particular, the average value of $\alpha_i$ over all $m$ candidate rows is $\|A\|_\F^2 / m = (f - \ell) / m$.
If the average of $\alpha_i$ over the selected pair $J$ were no larger than this value, then $\sum_{i \in J} \alpha_i \le 2\|A\|_\F^2 / m$, yielding
\[
 \|U_I^{-1}\|_\F^2
 \le f + \frac{3}{2} m + 2\|A\|_\F^2
 \le (k - 1/2)(n - k) + k + 1,
\]
which is precisely the Frobenius-norm bound in \Cref{thm:main}.
However, with uniform weights, \Cref{alg:opt2row} selects $J$ using only information from $B$ and provides no such control.
This suggests incorporating $\alpha_i$ into the row weights of \Cref{alg:opt2row}, just as BSQR accounts for them in its pivoting rule \eqref{eq:bsqr-rule}.

We now consider general positive weights $\{w_i\}_{i \in I_\ell^c}$ with $\sum_{i \in I_\ell^c} w_i \le 1$ and set $W = \diag(\sqrt{w_i})_{i \in J}$.
By \Cref{prop:opt2}, the selected pair $J$ satisfies $\|B_J^{-1} W\|_2^2 = \sigma_1^2 \le 1$ and $\|B_J^{-1} W\|_\F^2 = \sigma_1^2 + \sigma_2^2 \le 3 / 2$, where $\sigma_1 \ge \sigma_2 > 0$ are the singular values of $B_J^{-1} W$.
We therefore seek to bound $\|U_I^{-1}\|_\F^2$ in \eqref{eq:frob-identity} in terms of these quantities and the weights $w_i$.
Using $B_J^{-1} = (B_J^{-1} W) W^{-1}$, we have
\[
 \begin{aligned}
 \|U_I^{-1}\|_\F^2 &\le f + \|B_J^{-1} W\|_\F^2 \|W^{-1}\|_2^2 + \|B_J^{-1} W\|_2^2 \|W^{-1} A_J\|_\F^2 \\
 &= f + (\sigma_1^2 + \sigma_2^2) \max_{i \in J} \frac{1}{w_i} + \sigma_1^2 \sum_{i \in J} \frac{\alpha_i}{w_i} \le f + \frac{3}{2} \max_{i \in I_\ell^c} \frac{1}{w_i} + 2 \max_{i \in I_\ell^c} \frac{\alpha_i}{w_i},
 \end{aligned}
\]
where the last step relaxes $J$ to $I_\ell^c$ because $J$ is not known in advance.
However, any positive weights with $\sum_{i \in I_\ell^c} w_i \le 1$ satisfy $\max_{i \in I_\ell^c} (1 / w_i) \ge m$ and $\max_{i \in I_\ell^c} (\alpha_i / w_i) \ge \sum_{i \in I_\ell^c} \alpha_i = \|A\|_\F^2$, so
\[
 \frac{3}{2}\max_{i \in I_\ell^c}\frac{1}{w_i} + 2\max_{i \in I_\ell^c}\frac{\alpha_i}{w_i}
 \ge \frac{3}{2} m + 2\|A\|_\F^2.
\]
Equality in the first bound requires uniform weights, while equality in the second requires $w_i \propto \alpha_i$ (when $A \ne 0$).
Thus, unless all $\alpha_i$ are equal, the two-maxima bound strictly exceeds the target increment $\frac{3}{2} m + 2\|A\|_\F^2$.
The following lemma avoids this gap by bounding the two terms jointly with a single maximum.

\begin{lemma}[Two-row Frobenius-norm bound]\label{lem:block-bounds}
Let $U_I \in \R^{k \times k}$ be given by \eqref{eq:UI-inv} with orthogonal $Q \in \R^{k \times k}$, invertible $R \in \R^{\ell \times \ell}$ ($f = \|R^{-1}\|_\F^2$) and $B_J \in \R^{2 \times 2}$, and $A_J \in \R^{2 \times \ell}$ with rows $a_i^\top$ and squared row norms $\alpha_i = \|a_i\|_2^2$ indexed by $i \in J$ ($|J| = 2$).
For any positive weights $\{w_i\}_{i \in J}$, let $W = \diag(\sqrt{w_i})_{i \in J}$ and let $\sigma_1 \ge \sigma_2 > 0$ be the singular values of $B_J^{-1} W$.
Then
\begin{equation}\label{eq:general-frob}
 \|U_I^{-1}\|_\F^2
 \le f + \max_{i \in J}\frac{\sigma_1^2(1 + 2\alpha_i) + \sigma_2^2}{w_i}.
\end{equation}
\end{lemma}
\begin{proof}
Let $J = \{i_1, i_2\}$ and $H = (B_J^{-1} W)^\top(B_J^{-1} W) \in \R^{2 \times 2}$.
Then $H$ is symmetric positive definite with eigenvalues $\sigma_1^2 \ge \sigma_2^2 > 0$ and hence $H_{11} + H_{22} = \sigma_1^2 + \sigma_2^2$ with $H_{11}, H_{22} > 0$.
The first term of the increment in \eqref{eq:frob-identity} is
\[
 \|B_J^{-1}\|_\F^2
 = \operatorname{tr}\!\bigl((B_J^{-1})^\top B_J^{-1}\bigr)
 = \operatorname{tr}(W^{-1} H W^{-1})
 = \frac{H_{11}}{w_{i_1}} + \frac{H_{22}}{w_{i_2}}.
\]

To combine this with the second term $\|B_J^{-1} A_J\|_\F^2$, we seek an upper bound on $\|B_J^{-1} A_J\|_\F^2$ involving the diagonal entries $H_{11}$ and $H_{22}$.
Let $Z = W^{-1} A_J \in \R^{2 \times \ell}$ and denote its columns by $z_1, \dots, z_\ell \in \R^2$.
Then we have
\[
 \|B_J^{-1} A_J\|_\F^2
 = \sum_{j=1}^\ell \|(B_J^{-1} W) z_j\|_2^2
 = \sum_{j=1}^\ell z_j^\top H z_j.
\]
For any $y = (y_1, y_2)^\top \in \R^2$, let $\tilde y = (y_1, -y_2)^\top$.
Adding the two quadratic forms $y^\top H y$ and $\tilde y^\top H \tilde y$ cancels the off-diagonal terms and gives
\[
 2(H_{11} y_1^2 + H_{22} y_2^2)
 = y^\top H y + \tilde y^\top H \tilde y
 \ge y^\top H y + \sigma_2^2\|y\|_2^2
 \ge \Bigl(1 + \frac{\sigma_2^2}{\sigma_1^2}\Bigr) y^\top H y,
\]
where we used $\tilde y^\top H \tilde y \ge \sigma_2^2\|\tilde y\|_2^2 = \sigma_2^2\|y\|_2^2$ and $y^\top H y \le \sigma_1^2\|y\|_2^2$.
Rearranging yields
\[
 y^\top H y \le \frac{2\sigma_1^2}{\sigma_1^2 + \sigma_2^2}(H_{11} y_1^2 + H_{22} y_2^2).
\]
Applying this bound to each column $z_j = (Z_{1j}, Z_{2j})^\top$ and summing over $j = 1, \dots, \ell$, we obtain
\[
 \|B_J^{-1} A_J\|_\F^2
 \le \frac{2\sigma_1^2}{\sigma_1^2 + \sigma_2^2}
 \biggl(H_{11}\sum_{j=1}^\ell Z_{1j}^2 + H_{22}\sum_{j=1}^\ell Z_{2j}^2\biggr)
 = \frac{2\sigma_1^2}{\sigma_1^2 + \sigma_2^2}
 \biggl(H_{11}\frac{\alpha_{i_1}}{w_{i_1}} + H_{22}\frac{\alpha_{i_2}}{w_{i_2}}\biggr),
\]
since $Z = W^{-1} A_J = [w_{i_1}^{-1/2} a_{i_1}, w_{i_2}^{-1/2} a_{i_2}]^\top$.

Adding the two terms, we arrive at
\[
 \begin{aligned}
 \|B_J^{-1}\|_\F^2 + \|B_J^{-1} A_J\|_\F^2
 &\le \frac{H_{11}}{w_{i_1}} + \frac{H_{22}}{w_{i_2}}
    + \frac{2\sigma_1^2}{\sigma_1^2 + \sigma_2^2}
      \biggl(H_{11}\frac{\alpha_{i_1}}{w_{i_1}} + H_{22}\frac{\alpha_{i_2}}{w_{i_2}}\biggr) \\
 &= \frac{H_{11}}{\sigma_1^2 + \sigma_2^2}\,\frac{\sigma_1^2(1 + 2\alpha_{i_1}) + \sigma_2^2}{w_{i_1}}
    + \frac{H_{22}}{\sigma_1^2 + \sigma_2^2}\,\frac{\sigma_1^2(1 + 2\alpha_{i_2}) + \sigma_2^2}{w_{i_2}} \\
 &\le \max_{i \in J}\frac{\sigma_1^2(1 + 2\alpha_i) + \sigma_2^2}{w_i},
 \end{aligned}
\]
where the last inequality follows because $H_{11}+H_{22} = \sigma_1^2 + \sigma_2^2$ and $H_{11}, H_{22} > 0$.
Adding $f$ via \eqref{eq:frob-identity} proves \eqref{eq:general-frob}.
\end{proof}

Now apply \Cref{alg:opt2row} to $B$ with weights $w_i$.
By \Cref{prop:opt2}, the returned index set $J \subseteq I_\ell^c$ satisfies $\|B_J^{-1} W\|_2^2 = \sigma_1^2 \le 1$ and $\|B_J^{-1} W\|_\F^2 = \sigma_1^2 + \sigma_2^2 \le 3 / 2$.
Applying these two bounds to \eqref{eq:general-frob} and using $J \subseteq I_\ell^c$ gives
\begin{equation}\label{eq:frob-max}
 \|U_I^{-1}\|_\F^2
 \le f + \max_{i \in J}\frac{\sigma_1^2 + \sigma_2^2 + 2\alpha_i}{w_i}
 \le f + \max_{i \in I_\ell^c}\frac{3/2 + 2\alpha_i}{w_i}.
\end{equation}
Minimizing the right-hand side of \eqref{eq:frob-max} subject to $\sum_{i \in I_\ell^c} w_i \le 1$ yields $w_i \propto 3/2 + 2\alpha_i$ (normalized to sum to one), that is,
\begin{equation}\label{eq:fixed-weights}
 w_i = \frac{3 + 4\alpha_i}{3m + 4\|A\|_\F^2}, \qquad i \in I_\ell^c,
\end{equation}
with minimum value $\sum_{i \in I_\ell^c} (3/2 + 2\alpha_i) = \frac{3}{2} m + 2\|A\|_\F^2$.
Clearly, these weights satisfy $w_i \in (0, 1)$ and $\sum_{i \in I_\ell^c} w_i = 1$, so \Cref{prop:opt2} applies.

\begin{lemma}[Bounds of \Cref{thm:main} for $3 \le k \le n / 2$]\label{lem:direct}
Let $3 \le k \le n / 2$ and let $U \in \R^{n \times k}$ satisfy $U^\top U = I_k$.
Let $I_{k-2}$ be the index set of the first $k - 2$ pivots selected by BSQR on $U$, with partial QR factorization \eqref{eq:partial-qr-k-2}, and let $J \subseteq I_{k-2}^c$ be returned by \Cref{alg:opt2row} applied to $B$ with the weights \eqref{eq:fixed-weights}.
Then for $I = I_{k-2} \cup J$, the submatrix $U_I$ is invertible and satisfies both bounds in \eqref{eq:main-bound}.
\end{lemma}
\begin{proof}
By \Cref{prop:opt2}, $B_J$ is invertible, so \eqref{eq:UI-inv} implies that $U_I$ is invertible.
Substituting \eqref{eq:fixed-weights} into \eqref{eq:frob-max} and applying \eqref{eq:prefix-bounds} with $\ell = k - 2$ and $m = n - k + 2$ yield
\[
 \begin{aligned}
  \|U_I^{-1}\|_\F^2
  &\le f + \frac{3}{2} m + 2\|A\|_\F^2
   = 3 f + \frac{3}{2} m - 2\ell \\
  &\le (\ell + 1/2) m - 2\ell + k f_1
   = (k - 3/2)(n - k) + 1 + k f_1.
 \end{aligned}
\]
Using $f_1 \le n / k$ gives the Frobenius-norm bound in \eqref{eq:main-bound}.
Applying \eqref{eq:cauchy} from \Cref{thm:bsqr-refined} to the Frobenius-norm bound above yields
\[
  \|U_I^{-1}\|_2^2\le (k - 3/2)(n - k) + 1 + \Bigl(k - \frac{(k - 1)^2}{k}\Bigr) f_1 = (k - 3/2)(n - k) + 1 + \Bigl(2 - \frac{1}{k}\Bigr) f_1.
\]
Using $f_1 \le n / k$ again gives the spectral-norm bound in \eqref{eq:main-bound}.
\end{proof}

\subsection{Completing the algorithm via the orthogonal complement}
\label{sec:dual}

For $3 \le k \le n / 2$, \Cref{lem:direct} establishes the bounds of \Cref{thm:main}, while for $k = 2$ we apply \Cref{alg:opt2row} directly to $U$ with uniform weights.
Although the proof of \Cref{lem:direct} also yields \eqref{eq:main-bound} for $n / 2 < k \le n - 2$, its improvement $(n - k) / 2 - 1$ over BSQR diminishes as $k$ approaches $n$ and vanishes at $k = n - 2$ (where the Frobenius-norm bound in \eqref{eq:main-bound} reduces to the classical bound).
Because $\range(U)^\perp$ has smaller dimension $n - k < k$ when $n / 2 < k \le n - 2$, we instead select $n - k$ rows from an orthonormal basis $V \in \R^{n \times (n - k)}$ of $\range(U)^\perp$ using the procedure above and return the remaining $k$ rows, which strictly tightens both bounds and recovers $\|U_I^{-1}\|_2 \le \sqrt{n}$ at $k = n - 2$.
The following lemma shows that this selection on the orthogonal complement preserves both $\|U_I^{-1}\|_2$ and $\|U_I^{-1}\|_\F^2 - k$.

\begin{lemma}[Invariance under orthogonal complementation]\label{lem:duality}
Let $1 \le k \le n - 1$, let $U \in \R^{n \times k}$ and $V \in \R^{n \times (n - k)}$ be such that $[U, V] \in \R^{n \times n}$ is orthogonal, and let $I \subseteq \{1,\ldots,n\}$ be an index set of size $k$ with complement $I^c = \{1,\ldots,n\} \setminus I$.
Then $U_I$ is invertible if and only if $V_{I^c}$ is invertible, and in that case
\[
 \|U_I^{-1}\|_2 = \|V_{I^c}^{-1}\|_2, \qquad
 \|U_I^{-1}\|_\F^2 - k = \|V_{I^c}^{-1}\|_\F^2 - (n - k).
\]
\end{lemma}
\begin{proof}
Since $[U, V] \in \R^{n \times n}$ is orthogonal, we have $U U^\top + V V^\top = I_n$ and $V^\top V = I_{n - k}$.
In particular, extracting the $(I, I)$ block of the first identity and partitioning the second into the rows indexed by $I$ and $I^c$ give
\[
 I_k - U_I U_I^\top = V_I V_I^\top, \qquad
 I_{n - k} - V_{I^c}^\top V_{I^c} = V_I^\top V_I.
\]
Both matrices $V_I V_I^\top \in \R^{k \times k}$ and $V_I^\top V_I \in \R^{(n - k) \times (n - k)}$ are symmetric positive semidefinite with the same rank $r = \rank(V_I) \le \min\{k, n - k\}$ and the same nonzero eigenvalues $\mu_1, \ldots, \mu_r > 0$ (counted with multiplicity).
Furthermore, since $I_k - V_I V_I^\top = U_I U_I^\top$ is positive semidefinite, we have $\mu_j \le 1$ for all $j = 1, \ldots, r$.
Consequently, $U_I U_I^\top$ and $V_{I^c}^\top V_{I^c}$ have $r$ eigenvalues $1 - \mu_1, \ldots, 1 - \mu_r \ge 0$ together with $k - r$ and $n - k - r$ ones, respectively.

It follows that each of $U_I$ and $V_{I^c}$ is invertible if and only if $\mu_j < 1$ for all $j = 1, \ldots, r$.
In that case, the eigenvalues of $(U_I U_I^\top)^{-1}$ and $(V_{I^c}^\top V_{I^c})^{-1}$ consist of $(1 - \mu_1)^{-1}, \ldots, (1 - \mu_r)^{-1} > 1$ together with $k - r$ and $n - k - r$ ones, respectively.
Comparing the largest eigenvalues and the traces of $(U_I U_I^\top)^{-1}$ and $(V_{I^c}^\top V_{I^c})^{-1}$ yields
\[
 \|U_I^{-1}\|_2^2 = \frac{1}{1 - \|V_I\|_2^2} = \|V_{I^c}^{-1}\|_2^2, \qquad
 \|U_I^{-1}\|_\F^2 - k = \sum_{j=1}^r \Bigl(\frac{1}{1 - \mu_j} - 1\Bigr) = \|V_{I^c}^{-1}\|_\F^2 - (n - k). \qedhere
\]
\end{proof}

Together with the selection procedure developed in \Cref{sec:reduction} and the boundary cases, this yields the complete \bsqrmp{} algorithm summarized in \Cref{alg:optkrow}.

\begin{algorithm}[htb]
 \caption{\bsqrmp}
 \label{alg:optkrow}
 \begin{algorithmic}[1]
  \Require Matrix $U \in \R^{n \times k}$ ($1 \le k \le n$) with $U^\top U = I_k$
  \Ensure Index set $I \subseteq \{1,\ldots,n\}$ of size $k$ such that $U_I$ is invertible and satisfies \Cref{thm:main}
  \IIf{$k = n$} \Return $I = \{1,\ldots,n\}$ \EndIIf
  \If{$k > n / 2$}
   \State Compute an orthonormal basis $V \in \R^{n \times (n - k)}$ of $\range(U)^\perp$
   \State Select $I^c \subseteq \{1,\ldots,n\}$ by \Cref{alg:optkrow} on $V$, and \Return $I = \{1,\ldots,n\} \setminus I^c$
  \EndIf
  \IIf{$k = 1$} \Return $I = \{j_1\}$ with $j_1 \in \argmax_{1 \le i \le n} |u_{i,1}|$ \EndIIf
  \IIf{$k = 2$} \Return $I$ from \Cref{alg:opt2row} on $U$ with $w_i = 1 / n$ \EndIIf
  \State Run $k - 2$ steps of BSQR on $U$ to obtain $I_{k-2}$, $B$, and the squared row norms $\alpha_i$ of $A$ in \eqref{eq:partial-qr-k-2}
  \State Set $w_i \gets 3 + 4\alpha_i$ for $i \in I_{k-2}^c$ and normalize $w$ to sum to one
  \State Select a pair $J \subseteq I_{k-2}^c$ by \Cref{alg:opt2row} on $(B, w)$ and \Return $I = I_{k-2} \cup J$
 \end{algorithmic}
\end{algorithm}

We can now prove \Cref{thm:main} for \Cref{alg:optkrow}.

\begin{proof}[Proof of \Cref{thm:main}]
We first check the boundary cases $k \in \{1, n - 1, n\}$, where \eqref{eq:classical-bound} is attained and sharp.
For $k = n$, line~1 of \Cref{alg:optkrow} returns $I = \{1,\ldots,n\}$ in $\mathcal O(n)$ operations, and any orthogonal $U \in \R^{n \times n}$ has $\|U_I^{-1}\|_2 = 1$ and $\|U_I^{-1}\|_\F = \sqrt{n}$.
For $k = 1 < n$, line~6 selects a row with $|u_{j_1, 1}|^2 \ge 1 / n$ in $\mathcal O(n)$ operations, giving $\|U_I^{-1}\|_2 = \|U_I^{-1}\|_\F \le \sqrt{n}$.
For $k = n - 1 \ge 2$ (so $k > n / 2$), lines~2--5 form a unit vector $V \in \R^n$ spanning $\range(U)^\perp$ in $\mathcal O(nk^2)$ operations (via a full QR factorization of $U$) and apply line~6 to $V$.
By \Cref{lem:duality}, $U_I$ is invertible with $\|U_I^{-1}\|_2 \le \sqrt{n}$ and $\|U_I^{-1}\|_\F^2 = (n - 1) + \|V_{I^c}^{-1}\|_\F^2 - 1 \le 2(n - 1) = k(n - k + 1)$.
Both bounds in \eqref{eq:classical-bound} are attained when $U$ (for $k = 1$) or $V$ (for $k = n - 1$) has all entries of absolute value $1 / \sqrt{n}$ and are therefore sharp.

Now consider $k = 2$ and $k = n - 2$ (with $n \ge 4$).
For $k = 2$, line~7 of \Cref{alg:optkrow} runs \Cref{alg:opt2row} on $U$ with uniform weights in $\mathcal O(n)$ operations, so \Cref{prop:opt2} gives invertibility of $U_I$ together with $\|U_I^{-1}\|_2 \le \sqrt{n}$ and $\|U_I^{-1}\|_\F \le \sqrt{3n / 2}$.
For $k = n - 2 \ge 3$ (so $k > n / 2$ and $n = k + 2$), lines~2--5 form an orthonormal basis $V \in \R^{n \times 2}$ of $\range(U)^\perp$ via a full QR factorization of $U$ in $\mathcal O(n^2 k) = \mathcal O(nk^2)$ operations and apply line~7 to $V$ in $\mathcal O(n)$ operations.
By \Cref{lem:duality}, $U_I$ is invertible with $\|U_I^{-1}\|_2 \le \sqrt{n}$ and
\[
 \|U_I^{-1}\|_\F^2
 = k + \|V_{I^c}^{-1}\|_\F^2 - 2
 \le k + \frac{3}{2} n - 2
 = \frac{5}{2} k + 1
 = k(n - k + 1/2) + 1.
\]
Clearly, both bounds strictly tighten \eqref{eq:main-bound} since $k \ge 3$.

Finally, consider $3 \le k \le n - 3$.
For $3 \le k \le n / 2$, lines~8--10 of \Cref{alg:optkrow} return an invertible submatrix $U_I$ satisfying \eqref{eq:main-bound} by \Cref{lem:direct}.
In this case, the $k - 2$ BSQR steps take $\mathcal O(nk^2)$ operations and maintain the squared row norms $\alpha_i$ in \eqref{eq:fixed-weights}, while computing the weights and running \Cref{alg:opt2row} take $\mathcal O(n-k)$ operations.
For $n / 2 < k \le n - 3$, set $r = n - k$, so that $3 \le r < n / 2 < k$.
In lines~2--5 of \Cref{alg:optkrow}, forming $V \in \R^{n \times r}$ via a full QR factorization of $U$ takes $\mathcal O(n^2 k) = \mathcal O(nk^2)$ operations (since $k > n / 2$), and the recursive call on $V$ selects $I^c$ in $\mathcal O(nr^2) = \mathcal O(nk^2)$ operations.
By \Cref{lem:duality} and the $3 \le r < n / 2$ case already proved, $U_I$ is invertible, satisfies the spectral-norm bound obtained from \eqref{eq:main-bound} with $k$ replaced by $r = n - k$, and satisfies
\[
 \|U_I^{-1}\|_\F^2
 = k + \|V_{I^c}^{-1}\|_\F^2 - r
 \le k + (r - 1/2)k + 1
 = k(n - k + 1/2) + 1.
\]
It remains to verify that both bounds strictly tighten \eqref{eq:main-bound} for $n / 2 < k \le n - 3$.
For the Frobenius norm, subtracting $k(n - k + 1/2) + 1$ from the squared bound in \eqref{eq:main-bound} gives $(2k - n) / 2 > 0$.
For the spectral norm, let $h(n, s) = (s - 3/2)(n - s) + 1 + (2 - 1/s)n / s$ denote the squared spectral-norm bound in \eqref{eq:main-bound}.
Using $k + r = n$ and $k - r = 2k - n > 0$, we obtain
\[
 h(n, k) - h(n, r)
 = (2k - n)\biggl[\frac{1}{2} + \Bigl(1 - \frac{n}{kr}\Bigr)^2\biggr]
 \ge \frac{2k - n}{2} > 0,
\]
which shows that $h(n, r) < h(n, k)$ and completes the proof.
\end{proof}

\section{Applications to column subset selection, DEIM, and low-rank approximation}
\label{sec:applications}

One approach to low-rank approximation is to represent a matrix using a small subset of its columns or rows.
A similar idea arises in discrete empirical interpolation (DEIM), where we seek to approximate a vector using a small subset of its entries.
Both tasks lead naturally to the problem of selecting $k$ rows of an $n \times k$ matrix.

In this section, we use \bsqrmp{} as a common building block for these problems.
We begin with column subset selection and derive error bounds that will also be useful for DEIM, strong rank-revealing QR, and CUR/cross approximation.
Throughout this section, we consider only the nontrivial cases $2 \le k \le n - 2$ and count only the cost of index selection given the subspace bases.

We denote the refined upper bounds on $\|U_I^{-1}\|_2^2$ and $\|U_I^{-1}\|_\F^2$ in \Cref{thm:main} by $g_2(n,k)$ and $g_\F(n,k)$, respectively.
Explicitly, with $r = \min\{k, n - k\}$, we have
\begin{equation}\label{eq:g-bounds}
 \begin{aligned}
  g_2(n,k) &=
  \begin{cases}
   n, & r = 2,\\[3pt]
   \displaystyle\Bigl(r - \frac{3}{2}\Bigr)(n - r) + 1 + \Bigl(2 - \frac{1}{r}\Bigr)\frac{n}{r}, & r \ge 3,
  \end{cases}\\[6pt]
  g_\F(n,k) &= \Bigl(r - \frac{1}{2}\Bigr)(n - r) + k + 1.
 \end{aligned}
\end{equation}
These bounds satisfy the same symmetry relations as in \Cref{lem:duality},
\[
 g_2(n,k) = g_2(n,n-k), \qquad
 g_\F(n,k) - k = g_\F(n,n-k) - (n-k).
\]

\subsection{Column subset selection}
\label{sec:app-cssp}

Given $A \in \R^{m \times n}$, the column subset selection problem (CSSP) asks for a subset of $k$ columns of $A$ that best approximates the entire matrix.
More precisely, we seek an index set $J \subseteq \{1,\ldots,n\}$ of size $k$ such that the selected columns $C = A({:}, J)$ minimize the approximation error $\|A - CC^\dagger A\|$ in either the spectral or Frobenius norm.

Classical methods select columns by applying QRCP~\cite{BusingerGolub1965} or strong rank-revealing QR~\cite{GuEisenstat1996} directly to $A$.
Golub, Klema, and Stewart~\cite{GolubKlemaStewart1976} apply QRCP to $V_k^\top$, where the columns of $V_k$ are the leading $k$ right singular vectors of $A$.
The first $k$ pivots select $k$ rows of $V_k$ and hence the corresponding columns of $A$.
More recently, BSQR was used to select these rows, including for approximate right singular vectors~\cite{Damle2026}.

The connection between CSSP and submatrix selection can be made precise in the spectral norm.
Let $A_k$ denote the rank-$k$ truncated SVD of $A$.
It follows from a result of Osinsky~\cite[Theorem~2]{Osinsky2023} that
\[
 \sup_{\substack{m \ge 1,\; A \in \R^{m \times n} \\ \rank(A) > k}}
 \min_{|J| = k} \frac{\|A - CC^\dagger A\|_2}{\|A - A_k\|_2}
 = \max_{\substack{V \in \R^{n \times k} \\ V^\top V = I_k}}
 \min_{\substack{|J| = k \\ \det V_J \ne 0}} \|V_J^{-1}\|_2.
\]
The GTZ conjecture asserts that the right-hand side is at most $\sqrt{n}$.
Therefore, an equivalent formulation of the conjecture in the language of CSSP is that every real matrix $A$ with $n$ columns admits $k$ columns $C$ satisfying $\|A - CC^\dagger A\|_2 \le \sqrt{n}\,\|A - A_k\|_2$.

Given a matrix $V \in \R^{n \times k}$ with orthonormal columns such that $A \approx AVV^\top$, we use \bsqrmp{} to select $k$ rows of $V$ and take $J$ to be their index set.
The following proposition bounds the approximation error of $CC^\dagger A$ in terms of the initial approximation error $E_V = A - AVV^\top$.
In particular, $E_V = A - A_k$ when $V = V_k$.

\begin{proposition}[Column subset selection]\label{prop:cssp}
Let $A \in \R^{m \times n}$, let $2 \le k \le n - 2$, let $V \in \R^{n \times k}$ satisfy $V^\top V = I_k$, and set $E_V = A - AVV^\top$.
In $\mathcal O(nk^2)$ operations using only $V$, \bsqrmp{} (\Cref{alg:optkrow}) selects an index set $J \subseteq \{1,\ldots,n\}$ of size $k$ such that $V_J$ is invertible.
Let $S_J$ consist of the columns of $I_n$ indexed by $J$ and define the interpolatory projector $P_J = V(S_J^\top V)^{-1} S_J^\top = V V_J^{-1} S_J^\top$.
Then the selected columns $C = A({:}, J)$ simultaneously satisfy
\begin{equation}\label{eq:cssp-spectral}
 \|A - CC^\dagger A\|_2^2
 \le \|A - A P_J^\top\|_2^2
 \le g_2(n, k)\|E_V\|_2^2
\end{equation}
and
\begin{equation}\label{eq:cssp-frob}
  \|A - CC^\dagger A\|_\F^2 \le \|A - A P_J^\top\|_\F^2 \le \|E_V\|_\F^2 + \bigl(g_\F(n, k) - k\bigr)\|E_V\|_2^2.
\end{equation}
\end{proposition}
\begin{proof}
By \Cref{thm:main}, \bsqrmp{} selects $J$ in $\mathcal O(nk^2)$ operations using only $V$ such that $V_J = S_J^\top V$ is invertible with $\|V_J^{-1}\|_2^2 \le g_2(n, k)$ and $\|V_J^{-1}\|_\F^2 \le g_\F(n, k)$.
First, note that $AP_J^\top = C V_J^{-\top} V^\top$ and that $CC^\dagger A$ is the orthogonal projection of $A$ onto the column space of $C$.
This already gives the first inequalities in \eqref{eq:cssp-spectral} and \eqref{eq:cssp-frob}, since $CC^\dagger A$ is the best approximation to $A$ over all matrices of the form $CX$ in both norms.

We can write the interpolation error as
\[
 A - A P_J^\top = A - AVV^\top + AVV^\top - A P_J^\top = E_V - E_V P_J^\top.
\]
For the spectral norm, because $P_J$ is a nontrivial oblique projector with $\|I_n - P_J\|_2 = \|P_J\|_2 = \|V_J^{-1}\|_2$~\cite[Lemma~4.1]{SorensenEmbree2016}, we obtain
\[
 \|A - A P_J^\top\|_2^2
 \le \|I_n - P_J\|_2^2 \|E_V\|_2^2
 = \|V_J^{-1}\|_2^2 \|E_V\|_2^2
 \le g_2(n, k)\|E_V\|_2^2.
\]
For the Frobenius norm, by Pythagoras' theorem and the fact that $E_V = E_V(I_n - VV^\top)$ and $P_J V = V$, we obtain
 \begin{align*}
  \|A - A P_J^\top\|_\F^2 &= \|E_V\|_\F^2 + \|E_V P_J^\top\|_\F^2 =\|E_V\|_\F^2 + \|E_V(I_n - VV^\top)P_J^\top\|_\F^2 \\
  &\le \|E_V\|_\F^2 + \|E_V\|_2^2 \bigl(\|P_J\|_\F^2 - \|P_J V\|_\F^2\bigr) = \|E_V\|_\F^2 + \|E_V\|_2^2 \bigl(\|V_J^{-1}\|_\F^2 - k\bigr)\\
  &\le \|E_V\|_\F^2 + \bigl(g_\F(n, k) - k\bigr)\|E_V\|_2^2.\qedhere
 \end{align*}
\end{proof}

\paragraph{Comparison with other selection methods.}
For $E_V \ne 0$, let $r_{\mathrm{eff}} = \|E_V\|_\F^2 / \|E_V\|_2^2$ denote the stable rank of the residual (cf.~\cite[Remark~3]{Damle2026}).
We compare the relative approximation errors
\[
 \rho_2 = \frac{\|A - CC^\dagger A\|_2}{\|E_V\|_2}, \qquad
 \rho_\F = \frac{\|A - CC^\dagger A\|_\F}{\|E_V\|_\F}.
\]
For $V = V_k$, these are the approximation factors relative to the truncated SVD.
Dividing \eqref{eq:cssp-spectral} and \eqref{eq:cssp-frob} by $\|E_V\|_2^2$ and $\|E_V\|_\F^2$, and simplifying the spectral-norm bounds for $8 \le k \le n / 2$ as in \Cref{tab:intro-bounds}, yields the third row of \Cref{tab:cssp}, which compares the squared-factor bounds and column-selection costs of \bsqrmp{} with other methods.

\begin{table}[htb]
 \centering
 \caption{Simplified upper bounds on the squared relative approximation errors for $8 \le k \le n / 2$, $m \ge k$, and $E_V \ne 0$, with $r_{\mathrm{eff}} = \|E_V\|_\F^2 / \|E_V\|_2^2 \le n - k$.
 The same bounds hold for the interpolation error $A - AP_J^\top$.
 All bounds hold deterministically except for ARP (in expectation).}
 \label{tab:cssp}
 \renewcommand{\arraystretch}{1.3}
 \begin{tabular}{@{}lllll@{}}
  \toprule
  & & Cost & $\rho_2^2$ & $\rho_\F^2$ \\
  \midrule
  BSQR~\cite{Damle2026} & Eq.~\eqref{eq:classical-bound} & $\mathcal O(nk^2)$ & $k(n - k) + 1$ & $1 + \frac{k(n - k)}{r_{\mathrm{eff}}}$ \\
  Refined BSQR & Thm.~\ref{thm:bsqr-refined} & $\mathcal O(nk^2)$ & $(k - 1/2)(n - k) + 1$ & $1 + \frac{k(n - k)}{r_{\mathrm{eff}}}$ \\
  \bsqrmp{} & Prop.~\ref{prop:cssp} & $\mathcal O(nk^2)$ & $(k - 1)(n - k) + 1$ & $1 + \frac{(k - 1/2)(n - k) + 1}{r_{\mathrm{eff}}}$ \\
  \addlinespace[4pt]
  Osinsky~\cite{Osinsky2025} & Eq.~\eqref{eq:cssp-residual} & $\mathcal O(mnk)$ & $1 + k r_{\mathrm{eff}}$ & $k + 1$ \\
  ARP~\cite{CortinovisKressner2026} & Eq.~\eqref{eq:cssp-residual} & $\mathcal O(nk^2)$ & $1 + k r_{\mathrm{eff}}$ (exp.) & $k + 1$ (exp.) \\
  \bottomrule
 \end{tabular}
\end{table}

When BSQR (or exact maxvol) is applied to $V$ instead of \bsqrmp{}, the proof of \Cref{prop:cssp} remains unchanged with $g_2(n, k)$ and $g_\F(n, k)$ replaced by the classical bounds \eqref{eq:classical-bound} (and, for BSQR, the refined spectral bound in \Cref{thm:bsqr-refined}).
This gives the first and second rows of \Cref{tab:cssp}.
Thus \bsqrmp{} improves on classical BSQR and exact maxvol on $V$ regardless of $r_{\mathrm{eff}}$, with equality in the Frobenius bound only at $n = 4$, $k = 2$.
For $3 \le k \le n / 2$, even after the spectral refinement in \Cref{thm:bsqr-refined}, replacing the final two pivots of BSQR reduces both error bounds.

Osinsky's algorithm uses both $A$ and $V$, updating the residual $E_V$ in $\mathcal O(mnk + nk^2)$ operations ($\mathcal O(mnk)$ for $m \ge k$), and guarantees~\cite[Theorem~1]{Osinsky2025}
\begin{equation}\label{eq:cssp-residual}
 \begin{aligned}
  \|A - CC^\dagger A\|_2^2 &\le \|A - A P_J^\top\|_2^2 \le \|E_V\|_2^2 + k\|E_V\|_\F^2, \\
  \|A - CC^\dagger A\|_\F^2 &\le \|A - A P_J^\top\|_\F^2 \le (k + 1)\|E_V\|_\F^2.
 \end{aligned}
\end{equation}
Adaptive randomized pivoting (ARP)~\cite{CortinovisKressner2026} achieves the same bounds in expectation using only $V$.
These bounds are summarized in the last two rows of \Cref{tab:cssp}.
ARP draws $J$ with probability $|\det V_J|^2$, which amounts to volume sampling on the rows of $V$~\cite{Epperly2026}.
For $V = V_k$, this coincides with the projection determinantal point process with kernel $V_k V_k^\top$~\cite{BelhadjiBardenetChainais2020}.

When $\rank(A) \ge k$, classical volume sampling on the columns of $A$ draws $J$ with probability proportional to $\det(C^\top C)$~\cite{DeshpandeRademacher2010}.
For the projection $CC^\dagger A$, ARP with $V = V_k$ thus recovers the classical volume sampling bound~\cite[Theorem~1.3]{DeshpandeRademacherVempalaWang2006},
\[
 \mathbb E\|A - CC^\dagger A\|_\F^2 \le (k + 1)\|A - A_k\|_\F^2.
\]
In the worst case over all matrices $A$, the Frobenius factor $\sqrt{k + 1}$ is sharp even for the optimal choice of $k$ columns, and this already holds when $A - A_k$ has rank one ($r_{\mathrm{eff}} = 1$)~\cite[Proposition~3.3]{DeshpandeRademacherVempalaWang2006}.

\paragraph{Effect of singular value decay.}
For the remainder of this subsection, suppose $m \ge n$.
Since $E_V V = 0$, the basis approximation error $E_V$ has at most $n - k$ nonzero singular values, and its stable rank
\[
 r_{\mathrm{eff}}
 = \frac{\|E_V\|_\F^2}{\|E_V\|_2^2}
 = \sum_{i = 1}^{n - k} \frac{\sigma_i(E_V)^2}{\sigma_1(E_V)^2}
 \in [1, n - k]
\]
measures the decay of its singular values.
For $V = V_k$, they are the trailing singular values $\sigma_{k+1}(A), \ldots, \sigma_n(A)$ of $A$.
Fast singular value decay gives a small $r_{\mathrm{eff}}$, while a slowly decaying or flat singular value tail pushes $r_{\mathrm{eff}}$ toward $n - k$.

Since $r_{\mathrm{eff}} \le n - k$, the classical BSQR and exact maxvol bounds can at best match the bounds of Osinsky's algorithm and ARP, with equality at $r_{\mathrm{eff}} = n - k$.
If only the dimensions are known, substituting $r_{\mathrm{eff}} \le n - k$ into \eqref{eq:cssp-residual} gives the worst-case squared spectral factor $1 + k(n - k)$, which \bsqrmp{} reduces to $g_2(n, k)$ throughout $2 \le k \le n - 2$.
Alternative spectral bounds are available through interlacing polynomials at a higher computational cost~\cite{CaiXuXu2024,Xu2025}.

For a given $r_{\mathrm{eff}}$, comparing \eqref{eq:cssp-spectral} and \eqref{eq:cssp-frob} with \eqref{eq:cssp-residual} gives the thresholds
\[
 r_2^* = \frac{g_2(n, k) - 1}{k}, \qquad
 r_\F^* = \frac{g_\F(n, k) - k}{k}.
\]
In each norm, the bounds agree at the corresponding threshold, and \bsqrmp{} gives the smaller bound above it.
Direct calculation from \eqref{eq:g-bounds} shows that $1 < r_2^* < r_\F^* \le n - k$, with equality in the last inequality only at $n = 4$, $k = 2$.
The bounds therefore split into three regimes.
\begin{itemize}
 \item \emph{Decaying tail} ($r_{\mathrm{eff}} \le r_2^*$).
 Osinsky's algorithm and ARP give a smaller Frobenius bound and a spectral bound no larger than that of \bsqrmp{}.
 \item \emph{Moderately flat tail} ($r_2^* < r_{\mathrm{eff}} \le r_\F^*$).
 \bsqrmp{} gives a smaller spectral bound, while Osinsky's algorithm and ARP give a Frobenius bound no larger than that of \bsqrmp{}.
 \item \emph{Very flat tail} ($r_\F^* < r_{\mathrm{eff}} \le n - k$).
 \bsqrmp{} gives smaller bounds in both norms.
\end{itemize}
With $r = \min\{k, n - k\}$, the normalized Frobenius threshold
\[
 \frac{r_\F^*}{n - k} = 1 - \frac{1}{2r} + \frac{1}{r(n - r)}
\]
approaches $1$ as $r \to \infty$, so the third regime requires a very flat tail when $r$ is large.

\paragraph{The case of a flat tail.}
We now consider the case where $r_{\mathrm{eff}}$ attains its maximum value $n - k$.
This happens precisely when
\[
 \sigma_1(E_V) = \cdots = \sigma_{n-k}(E_V) = \sigma > 0.
\]
For $V = V_k$, this means that the trailing singular values of $A$ form a flat tail, which models a noise floor~\cite[Remark~3]{Damle2026}.
Since $\|E_V\|_2 = \sigma$ and $\|E_V\|_\F = \sqrt{n-k}\,\sigma$, the bounds for \bsqrmp{} in \Cref{prop:cssp} reduce to
\[
 \rho_2^2 \le g_2(n,k), \qquad
 \rho_\F^2 \le 1 + \frac{g_\F(n,k) - k}{n-k}
 = 1 + k\frac{r_\F^*}{n-k}
 = k+1 - \frac{n-r-2}{2(n-k)}.
\]
For $n \ge 5$, we have $n-r > 2$, so $\rho_\F$ is strictly below the optimal worst-case factor $\sqrt{k+1}$.

\subsection{Discrete empirical interpolation}

Given a vector $f \in \R^n$ that is well approximated by a low-dimensional subspace, i.e., $f \approx V V^\top f$ for some orthonormal basis $V \in \R^{n \times k}$, the discrete empirical interpolation method (DEIM)~\cite{ChaturantabutSorensen2010} seeks to approximate $f$ using only $k$ entries of $f$.
DEIM uses the oblique projector $P_J = V(S_J^\top V)^{-1} S_J^\top$ instead of the orthogonal projector $VV^\top$ and returns the approximation
\[
 f \approx P_J f = V(S_J^\top V)^{-1} S_J^\top f = V V_J^{-1} f_J,
\]
where $f_J = S_J^\top f$ consists of the entries of $f$ indexed by $J$ and $V_J = S_J^\top V$ is the corresponding submatrix of $V$.
Classical DEIM selects $J$ greedily via LUPP~\cite{ChaturantabutSorensen2010}, QDEIM uses QRCP on $V^\top$~\cite{DrmacGugercin2016}, and subsequent variants employ strong rank-revealing QR~\cite{DrmacSaibaba2018} or randomized sampling~\cite{Saibaba2020}.

To assess the quality of an index set $J$, we compare the DEIM approximation $P_J f$ with the best approximation $VV^\top f$ to $f$ in the column space of $V$.
For any $J$ with invertible $V_J$, we have $P_J V = V$ and hence, as in the proof of \Cref{prop:cssp} with $A = f^\top$,
\[
 \|f - P_J f\|_2 = \|(I_n - P_J)(f - VV^\top f)\|_2
 \le \|I_n - P_J\|_2\,\|f - VV^\top f\|_2.
\]
This bound is sharp for each such $J$.
Indeed, since $I_n - P_J$ vanishes on $\range(V)$, it attains its spectral norm on $\range(V)^\perp$, so
\[
 \sup_{f \notin \range(V)} \frac{\|f - P_J f\|_2}{\|f - VV^\top f\|_2}
 = \sup_{0 \ne f \in \range(V)^\perp} \frac{\|(I_n - P_J) f\|_2}{\|f\|_2}
 = \|I_n - P_J\|_2
 = \|V_J^{-1}\|_2,
\]
where the last equality follows from~\cite[Lemma~4.1]{SorensenEmbree2016}.
Thus, minimizing the worst-case relative DEIM error over $J$ is equivalent to minimizing $\|V_J^{-1}\|_2$.
For $J$ selected by \bsqrmp{}, applying \Cref{thm:main} gives the following guarantee.

\begin{proposition}[DEIM]\label{prop:deim}
Let $2 \le k \le n - 2$ and let $V \in \R^{n \times k}$ satisfy $V^\top V = I_k$.
In $\mathcal O(nk^2)$ operations, \bsqrmp{} selects $k$ indices $J$ such that $V_J$ is invertible and
\[
 \|f - P_J f\|_2 \le \sqrt{g_2(n, k)}\,\|f - VV^\top f\|_2
 \qquad \text{for all } f \in \R^n.
\]
\end{proposition}

\Cref{prop:deim} sharpens the exponential bound for QDEIM~\cite{DrmacGugercin2016} as well as the strong rank-revealing QR~\cite{DrmacSaibaba2018}, classical BSQR, and exact maxvol bounds uniformly for all $f \in \R^n$.
By contrast, ARP gives the expectation bounds~\cite[Corollary~3.1]{CortinovisKressner2026}
\[
 \mathbb E\|f - P_J f\|_2^2 \le (k + 1)\|f - VV^\top f\|_2^2, \qquad
 \mathbb E\|V_J^{-1}\|_2^2 \le 1 + k(n - k),
\]
where the smaller $k + 1$ factor holds for each fixed $f$, while the second inequality matches the classical bound in expectation.

\subsection{Strong rank-revealing QR}

For a matrix $V^\top \in \R^{k \times n}$ with orthonormal rows, a pivoted QR factorization takes the form
\[
 V^\top \Pi = Q [R_{11},\; R_{12}],
\]
where $\Pi = [S_J,\; S_{J^c}]$ is a column permutation, $Q \in \R^{k \times k}$ is orthogonal, and $R_{11} \in \R^{k \times k}$ is upper triangular.
Because $V^\top$ has only $k$ rows, there is no trailing $R_{22}$ block, so a strong rank-revealing QR factorization~\cite{GuEisenstat1996,Damle2026} seeks a permutation $\Pi$ for which both $R_{11}^{-1}$ and the coefficient matrix $R_{11}^{-1} R_{12}$ have controlled size.
In particular, $V_J^\top = Q R_{11}$ and $V_{J^c}^\top = Q R_{12}$, so $R_{11}^{-1} R_{12} = V_J^{-\top} V_{J^c}^\top$ whenever $V_J$ is invertible.
Its transpose $V_{J^c} V_J^{-1}$ is precisely the coefficient matrix estimating the unsampled DEIM entries, $(P_J f)_{J^c} = V_{J^c} V_J^{-1} f_J$.
Because $V^\top$ has orthonormal rows and both $\Pi$ and $Q$ are orthogonal, we have $R_{11} R_{11}^\top + R_{12} R_{12}^\top = I_k$.
Multiplying on the left by $R_{11}^{-1}$ and on the right by $R_{11}^{-\top}$ yields
\[
 R_{11}^{-1} R_{11}^{-\top} = I_k + (R_{11}^{-1} R_{12})(R_{11}^{-1} R_{12})^\top.
\]
Since $Q$ is orthogonal, we have $\|R_{11}^{-1}\| = \|V_J^{-1}\|$ in both the spectral and Frobenius norms.
Taking the largest eigenvalue and the trace of the identity above and applying \Cref{thm:main} gives the following normwise strong rank-revealing QR bounds for $V^\top$.

\begin{proposition}[Strong rank-revealing QR for orthonormal rows]\label{prop:srrqr}
Let $2 \le k \le n - 2$ and let $V \in \R^{n \times k}$ satisfy $V^\top V = I_k$.
In $\mathcal O(nk^2)$ operations, \bsqrmp{} determines a permutation $\Pi = [S_J,\; S_{J^c}]$ such that the QR factorization $V^\top \Pi = Q[R_{11},\; R_{12}]$ has invertible $R_{11}$ satisfying
\[
 \|R_{11}^{-1}\|_2^2 = 1 + \|R_{11}^{-1} R_{12}\|_2^2 \le g_2(n, k), \qquad
 \|R_{11}^{-1}\|_\F^2 = k + \|R_{11}^{-1} R_{12}\|_\F^2 \le g_\F(n, k).
\]
\end{proposition}

These normwise bounds sharpen the classical BSQR and exact maxvol bounds for $V^\top$~\cite{Osinsky2025,Damle2026} without column exchanges, though they do not enforce the entrywise condition $|(R_{11}^{-1} R_{12})_{ij}| \le 1 + \varepsilon$ used in strong rank-revealing QR and swap-based maxvol~\cite{GuEisenstat1996,Goreinov2010GoodSubmatrix,MikhalevOseledets2018,DamleGlasTownsendYu2026}.

The same construction extends to any full-row-rank matrix $W \in \R^{k \times n}$ by computing a thin QR factorization $W^\top = V R_W$ and applying \bsqrmp{} to $V$, at a total cost of $\mathcal O(nk^2)$ operations.
The bounds on the interpolation coefficients carry over unchanged since
\[
 W({:}, J) = R_W^\top V_J^\top, \qquad
 W({:}, J)^{-1} W({:}, J^c) = V_J^{-\top} V_{J^c}^\top = R_{11}^{-1} R_{12}.
\]
Since $R_W^\top = W({:}, J) V_J^{-\top}$ has the same singular values as $W$ and $\|V_J\|_2 \le 1$, we obtain
\[
 \frac{\sigma_i(W)}{\sqrt{g_2(n, k)}} \le \sigma_i\bigl(W({:}, J)\bigr) \le \sigma_i(W), \qquad i = 1, \ldots, k.
\]
This sharpens the singular value bounds in~\cite[Section~6.4]{Damle2026} and~\cite[Section~2.2]{DrmacSaibaba2018} without column exchanges.

\subsection{CUR and cross approximation}

In \Cref{sec:app-cssp}, we approximated $A \in \R^{m \times n}$ by its orthogonal projection $CC^\dagger A$ onto the span of $k$ selected columns $C = A({:}, J)$.
We now seek an approximation that also uses $k$ rows $R = A(I, {:})$.
Throughout this subsection, we assume $m \ge n$, transposing $A$ if necessary.

\paragraph{CUR approximation.}
Projecting the rows of $CC^\dagger A$ onto the row space of $R$ gives the CUR approximation~\cite{SorensenEmbree2016}
\[
 A \approx CC^\dagger A R^\dagger R = C(C^\dagger A R^\dagger)R.
\]
To relate the CUR error to the two projection errors, we write
\[
 A - CC^\dagger A R^\dagger R = (A - CC^\dagger A) + CC^\dagger(A - A R^\dagger R).
\]
It follows that~\cite{Osinsky2025,CortinovisKressner2026}
\begin{equation}\label{eq:cur-split}
 \|A - CC^\dagger A R^\dagger R\|^2
 \le \|A - CC^\dagger A\|^2 + \|A - A R^\dagger R\|^2
\end{equation}
in both the spectral and Frobenius norms.
The two terms on the right are the squared CSSP errors for $A$ and $A^\top$, respectively.
Given $A \approx AVV^\top$ and $A \approx UU^\top A$, we can therefore select $J$ from $V$ and $I$ from $U$ independently.
Applying \Cref{prop:cssp} to $(A, V)$ and $(A^\top, U)$ in \eqref{eq:cur-split} yields the following bounds.

\begin{proposition}[CUR approximation]\label{prop:cur}
Let $A \in \R^{m \times n}$ with $m \ge n$, let $2 \le k \le n - 2$, and let $U \in \R^{m \times k}$ and $V \in \R^{n \times k}$ satisfy $U^\top U = V^\top V = I_k$, with $E_U = A - UU^\top A$ and $E_V = A - AVV^\top$.
In $\mathcal O\bigl((m + n)k^2\bigr)$ operations using only $U$ and $V$, \bsqrmp{} selects index sets $J$ and $I$ of size $k$ from $V$ and $U$, respectively, such that $C = A({:}, J)$ and $R = A(I, {:})$ satisfy
\[
 \begin{aligned}
  \|A - CC^\dagger A R^\dagger R\|_2^2
  &\le g_2(n, k)\|E_V\|_2^2 + g_2(m, k)\|E_U\|_2^2,\\
  \|A - CC^\dagger A R^\dagger R\|_\F^2
  &\le \|E_V\|_\F^2 + \bigl(g_\F(n, k) - k\bigr)\|E_V\|_2^2 + \|E_U\|_\F^2 + \bigl(g_\F(m, k) - k\bigr)\|E_U\|_2^2.
 \end{aligned}
\]
\end{proposition}

Each bound in \Cref{prop:cur} is a sum of two CSSP bounds, so the comparison with other methods in \Cref{sec:app-cssp} carries over to CUR approximation directly.

\paragraph{Cross approximation.}
Forming the middle factor $C^\dagger A R^\dagger$ in the CUR approximation in general requires access to the full matrix $A$.
To construct an approximation from $C$ and $R$ alone, we can interpolate $A$ on the selected rows and columns.
This gives the cross (or skeleton) approximation~\cite{GTZ1997theory}
\[
 A \approx C A(I, J)^{-1} R,
\]
provided that $A(I, J)$ is invertible.
For $\rank(A) \ge k$, maximizing $|\det A(I, J)|$ gives the entrywise error bound~\cite{GoreinovTyrtyshnikov2001}
\[
 \max_{i,j}|(A - C A(I, J)^{-1} R)_{ij}| \le (k + 1)\sigma_{k+1}(A),
\]
but finding such a maximum-volume submatrix is NP-hard for general $k$~\cite{Papadimitriou1984}.

For the construction of a cross approximation, we first select $J$ from $V$ by \bsqrmp{} to form $C = A({:}, J)$.
Choosing the rows independently as in CUR approximation need not give an invertible $A(I, J)$, so we use the selected columns to guide the row selection~\cite{Osinsky2025,CortinovisKressner2026}.
Suppose that $C$ has rank $k$ and compute a thin QR factorization $C = Q R_C$.
Applying \bsqrmp{} to $Q$ yields an index set $I$ of size $k$ with invertible $Q_I$, so $A(I, J) = Q_I R_C$ is invertible and
\[
 C A(I, J)^{-1} R = Q R_C (Q_I R_C)^{-1} R = Q Q_I^{-1} R = P_I A,
\]
where $P_I = Q Q_I^{-1} S_I^\top$ is the oblique projector onto $\range(Q) = \range(C)$.
Since $P_I Q = Q$ and $QQ^\top = CC^\dagger$, the cross approximation error satisfies
\[
 A - C A(I, J)^{-1} R
 = (I_m - P_I) A
 = (I_m - P_I)(I_m - QQ^\top) A
 = (I_m - P_I)(A - CC^\dagger A).
\]
Because $\|I_m - P_I\|_2 = \|Q_I^{-1}\|_2$, combining \Cref{thm:main} with \eqref{eq:cssp-spectral} gives
\[
 \|A - C A(I, J)^{-1} R\|_2^2
 \le \|Q_I^{-1}\|_2^2\,\|A - CC^\dagger A\|_2^2
 \le g_2(m, k)\,g_2(n, k)\|E_V\|_2^2.
\]

\paragraph{Alternative row selection.}
In both approximations, selecting the rows by \bsqrmp{} introduces a factor of $g_2(m, k)$ in the squared spectral error bound.
For CUR approximation, the contributions from column and row selection add, and the term $g_2(m, k)\|E_U\|_2^2$ in \Cref{prop:cur} can dominate when $m \gg n$.
For cross approximation, the factors multiply, so even for $m = n$ their product grows quadratically in $n - k$ for fixed $k$.

To avoid the factor $g_2(m, k)$, we keep the columns selected by \bsqrmp{} from $V$ and instead select the rows using Osinsky's algorithm or ARP.

For CUR approximation, applying Osinsky's algorithm to $(A^\top, U)$ or ARP to $U$ gives, by \eqref{eq:cssp-residual} (in expectation for ARP),
\[
 \|A - A R^\dagger R\|_2^2
 \le \|E_U\|_2^2 + k\|E_U\|_\F^2
 \le (1 + kn)\|E_U\|_2^2,
\]
where the second inequality holds because $E_U$ has only $n$ columns, so the factor $1 + kn$ is independent of $m$.
Substituting the first inequality and \eqref{eq:cssp-spectral} into \eqref{eq:cur-split} yields
\[
 \|A - CC^\dagger A R^\dagger R\|_2^2
 \le g_2(n, k)\|E_V\|_2^2 + \|E_U\|_2^2 + k\|E_U\|_\F^2,
\]
deterministically in $\mathcal O(mnk)$ total operations for Osinsky's algorithm and in expectation in $\mathcal O\bigl((m + n)k^2\bigr)$ operations for ARP.
In particular, when $U$ and $V$ come from the rank-$k$ truncated SVD $A_k$ (so $E_U = E_V = A - A_k$ has rank at most $n - k$), this gives the worst-case squared factor $g_2(n, k) + 1 + k(n - k)$, strictly improving the factor $2 + 2k(n - k)$ of~\cite[Theorem~2]{Osinsky2025}.

For cross approximation, we again select $J$ from $V$ by \bsqrmp{}, compute a thin QR factorization $C = Q R_C$, and then select $I$ by applying Osinsky's algorithm to $(A^\top, Q)$ or ARP to $Q$, as summarized in \Cref{alg:cross}.
Once $V$ is given, the ARP variant requires access only to the selected columns and rows of $A$, while Osinsky's algorithm uses the full matrix.

\begin{algorithm}[htb]
 \caption{Cross approximation with \bsqrmp{} column selection}
 \label{alg:cross}
 \begin{algorithmic}[1]
  \Require Matrix $A \in \R^{m \times n}$ ($m \ge n$), basis $V \in \R^{n \times k}$ ($2 \le k \le n - 2$) with $V^\top V = I_k$
  \Ensure Index sets $I \subseteq \{1,\ldots,m\}$ and $J \subseteq \{1,\ldots,n\}$ of size $k$ satisfying \Cref{prop:crossk}
  \State Select $J$ by applying \bsqrmp{} (\Cref{alg:optkrow}) to $V$
  \State Compute a thin QR factorization $A({:}, J) = Q R_C$
  \State Select $I$ by applying Osinsky's algorithm to $(A^\top, Q)$ or ARP to $Q$, and \Return $I, J$
 \end{algorithmic}
\end{algorithm}

Both row-selection methods return an invertible $Q_I$ (almost surely for ARP), so $A(I, J) = Q_I R_C$ is invertible whenever $C$ has rank $k$.
Recall that $(A - C A(I, J)^{-1} R)^\top = A^\top - A^\top P_I^\top$ (with $P_I = Q Q_I^{-1} S_I^\top$) and $A^\top - A^\top Q Q^\top = (A - CC^\dagger A)^\top$.
Applying \eqref{eq:cssp-residual} to $A^\top$ with basis $Q$ therefore yields
\begin{equation}\label{eq:cross-step2}
 \begin{aligned}
  \|A - C A(I, J)^{-1} R\|_2^2 &\le \|A - CC^\dagger A\|_2^2 + k\|A - CC^\dagger A\|_\F^2,\\
  \|A - C A(I, J)^{-1} R\|_\F^2 &\le (k + 1)\|A - CC^\dagger A\|_\F^2,
 \end{aligned}
\end{equation}
deterministically for Osinsky's algorithm and in expectation for ARP.
Substituting \Cref{prop:cssp} into \eqref{eq:cross-step2} yields the following proposition.

\begin{proposition}[Cross approximation]\label{prop:crossk}
Let $A \in \R^{m \times n}$ with $m \ge n$, let $2 \le k \le n - 2$, let $V \in \R^{n \times k}$ satisfy $V^\top V = I_k$, and set $E_V = A - AVV^\top$.
Let $I, J$ be the index sets returned by \Cref{alg:cross} and set $C = A({:}, J)$ and $R = A(I, {:})$.
If $C$ has rank $k$, then $A(I, J)$ is invertible and
\begin{equation}\label{eq:crossk-bound}
 \begin{aligned}
  \|A - C A(I, J)^{-1} R\|_2^2
  &\le g_2(n, k)\|E_V\|_2^2 + k\bigl(\|E_V\|_\F^2 + (g_\F(n, k) - k)\|E_V\|_2^2\bigr),\\
  \|A - C A(I, J)^{-1} R\|_\F^2
  &\le (k + 1)\bigl(\|E_V\|_\F^2 + (g_\F(n, k) - k)\|E_V\|_2^2\bigr).
 \end{aligned}
\end{equation}
With Osinsky's row selection, the guarantees are deterministic and the total selection cost is $\mathcal O(mnk)$.
With ARP, invertibility holds almost surely and these bounds hold in expectation at a total cost of $\mathcal O\bigl((m + n)k^2\bigr)$.
\end{proposition}

Compared with using refined BSQR (\Cref{thm:bsqr-refined}) in step~1 of \Cref{alg:cross}, replacing the final two pivots in \bsqrmp{} reduces both squared bounds in \eqref{eq:crossk-bound} by $(k + 1)\bigl((n - k) / 2 - 1\bigr)\|E_V\|_2^2$ for $3 \le k \le n / 2$.
Because the Frobenius error carries a factor of $k$ in \eqref{eq:cross-step2}, improving the Frobenius bound reduces the squared spectral bound by order $k(n - k)$, while \Cref{thm:bsqr-refined} improves only the first term.

Using ARP in both steps of \Cref{alg:cross} gives ARPcross~\cite{CortinovisKressner2026}, while using Osinsky's algorithm in both steps gives its deterministic counterpart (cf.~\cite[Theorem~2]{Osinsky2025}).
Substituting \eqref{eq:cssp-residual} into \eqref{eq:cross-step2} gives the corresponding bounds for both methods (extending the Frobenius-norm guarantee for ARPcross in~\cite[Theorem~4.1]{CortinovisKressner2026} to the spectral norm as well).
For $E_V \ne 0$, similarly to the discussion at the end of \Cref{sec:app-cssp}, the bounds in \Cref{prop:crossk} improve on those of both methods whenever
\[
 r_{\mathrm{eff}} > \frac{r_2^* + k r_\F^*}{k + 1}
 \qquad\text{and}\qquad
 r_{\mathrm{eff}} > r_\F^*
\]
in the spectral and Frobenius norms, respectively.

Finally, since $E_V V = 0$ implies $\rank(E_V) \le n - k$, we have $\|E_V\|_\F^2 \le (n - k)\|E_V\|_2^2$.
Substituting this inequality into \eqref{eq:crossk-bound} and using the symmetry relation following \eqref{eq:g-bounds} yields the dimension-only bounds for \Cref{alg:cross} (in expectation for ARP)
\[
 \begin{aligned}
  \|A - C A(I, J)^{-1} R\|_2^2 &\le \bigl(g_2(n, k) + k\,g_\F(n, n - k)\bigr)\|E_V\|_2^2,\\
  \|A - C A(I, J)^{-1} R\|_\F^2 &\le (k + 1)\,g_\F(n, n - k)\|E_V\|_2^2,
 \end{aligned}
\]
which improve on the bounds of~\cite[Theorem~2]{Osinsky2025} and ARPcross (strictly in the spectral norm for all $2 \le k \le n - 2$, and in the Frobenius norm for all $n \ge 5$),
\[
 \begin{aligned}
  \|A - C A(I, J)^{-1} R\|_2^2 &\le \bigl(1 + k(k + 2)(n - k)\bigr)\|E_V\|_2^2,\\
  \|A - C A(I, J)^{-1} R\|_\F^2 &\le (k + 1)^2(n - k)\|E_V\|_2^2.
 \end{aligned}
\]

\section{Numerical experiments}
\label{sec:experiments}

For $3 \le k \le n / 2$, \bsqrmp{} differs from BSQR only in the choice of the final two pivots, and for $k > n / 2$ it passes to the orthogonal complement.
In \Cref{sec:exp-standard}, we first examine how this modification affects submatrix quality and runtime on standard orthonormal bases.
In \Cref{sec:exp-chain}, we then construct a structured example where joint weighted selection of the final two pivots becomes crucial.
Finally, in \Cref{sec:exp-apps}, we evaluate the resulting performance on the low-rank approximation problems of~\cite[Sections~6.1--6.4]{CortinovisKressner2026}.
All experiments were performed in MATLAB R2025a.
Further implementation details and a link to the code and data are provided in the \hyperref[sec:reproducibility]{Reproducibility Statement}.

\subsection{Comparison with standard pivoting strategies}
\label{sec:exp-standard}

We compare \bsqrmp{} (\Cref{alg:optkrow}) against BSQR~\cite{Damle2026}, maxvol (initialized by LUPP with swap tolerance $\varepsilon = 5 \cdot 10^{-2}$)~\cite{Goreinov2010GoodSubmatrix}, QRCP, and LUPP in both $\|U_I^{-1}\|_2$ and $\|U_I^{-1}\|_\F$ across three standard basis families at $n = 1000$:
\begin{enumerate}
 \item \emph{Gaussian bases}~\cite{DrmacGugercin2016,Damle2026,KozyrevOsinsky2026,OsinskyKozyrev2026}: orthonormalized standard Gaussian matrices for $k \in \{10, \allowbreak 20, \allowbreak 50, \allowbreak 100, \allowbreak 250, \allowbreak 500, \allowbreak 750, \allowbreak 900, \allowbreak 950\}$.
 \item \emph{Polynomial interpolation}~\cite{SommarivaVianello2009,BosDeMarchiSommarivaVianello2010,Damle2026}: Chebyshev polynomials $T_0, \ldots, T_{k-1}$ evaluated on $n$ equispaced nodes in $[-1, 1]$ and orthonormalized by thin QR for $k \in \{10, \allowbreak 20, \allowbreak \ldots, \allowbreak 80\}$.
 \item \emph{Graph incidence bases}~\cite{AvronBoutsidis2013,KozyrevOsinsky2026,OsinskyKozyrev2026}: for $k \in \{50, \allowbreak 75, \allowbreak 100, \allowbreak 125, \allowbreak 150, \allowbreak 200, \allowbreak 250\}$, consider a random connected simple graph on $k + 1$ vertices and $n$ edges with i.i.d.\ edge weights $w_{uv} \sim \operatorname{Unif}(0, 1)$, and form its weighted incidence matrix with column $\sqrt{w_{uv}}\,(e_u - e_v)$ for each edge $(u, v)$.
 Since the graph is connected, this matrix has rank $k$, and $U$ consists of its $k$ leading right singular vectors (every invertible $k$-row selection corresponds to a spanning tree).
\end{enumerate}

\begin{figure}[!htb]
 \centering
 \includegraphics[width=\linewidth]{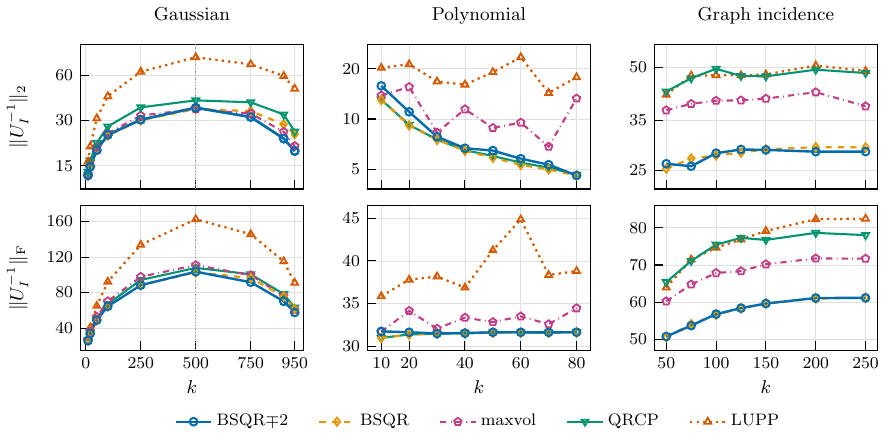}
 \caption{Inverse norms $\|U_I^{-1}\|_2$ (top) and $\|U_I^{-1}\|_\F$ (bottom) on the three standard basis families at $n = 1000$ (medians over $30$ draws for the Gaussian and graph-incidence bases).}
 \label{fig:standard-bases}
\end{figure}

For the Gaussian and graph-incidence families, \Cref{fig:standard-bases} reports medians over $30$ independent draws for each $k$.
Across all three families, \bsqrmp{} and BSQR give very similar results in both norms, but LUPP consistently produces much larger inverse norms.
On the Gaussian bases with $k \le n / 2$, changing the final two pivots of BSQR has little effect on either norm, while for $k > n / 2$ passing to the orthogonal complement in \Cref{alg:optkrow} gives \bsqrmp{} the smallest medians in both norms.
On the polynomial basis, \bsqrmp{}, BSQR, and QRCP are very close in both norms, while maxvol gives noticeably larger values.
On the graph-incidence bases, \bsqrmp{} and BSQR clearly outperform all other methods in both norms, with only minor differences between the two.

To assess the computational overhead of the modification, \Cref{tab:runtime} compares median runtimes on orthonormalized Gaussian matrices at $n = 1000$ (over $20$ repetitions), where \bsqrmp{} and BSQR share the same underlying BSQR implementation.
For $k \le n / 2$, the overhead of \bsqrmp{} over BSQR is essentially the $\mathcal O(n - k)$ weighted two-row step of \Cref{alg:opt2row}, whose share drops to about $1\%$ at $k = 500$ as the $\mathcal O(nk^2)$ BSQR cost dominates.
For $k > n / 2$, passing to the orthogonal complement in \Cref{alg:optkrow} reduces the pivoting dimension from $k$ to $n - k$ and makes \bsqrmp{} substantially faster than direct BSQR, even including the cost of computing the orthogonal complement.
The same complementation strategy could equally be applied to BSQR.

\begin{table}[htb]
 \centering
 \caption{Median MATLAB runtimes (ms) on orthonormalized Gaussian matrices at $n = 1000$.}
 \label{tab:runtime}
 \begin{tabular}{@{}lrrrrrrr@{}}
  \toprule
  & \multicolumn{7}{c}{Number of columns $k$} \\
  \cmidrule(l){2-8}
  & $10$ & $50$ & $100$ & $250$ & $500$ & $750$ & $900$ \\
  \midrule
  \bsqrmp{} & $11.72$ & $20.47$ & $36.40$ & $187.97$ & $563.51$ & $238.19$ & $83.28$ \\
  BSQR & $0.98$ & $10.25$ & $26.76$ & $180.28$ & $558.74$ & $999.96$ & $1225.96$ \\
  Two-row step & $10.74$ & $10.37$ & $9.93$ & $8.28$ & $5.63$ & $8.29$ & $9.92$ \\
  \bottomrule
 \end{tabular}
\end{table}

\subsection{The choice of the final two pivots}
\label{sec:exp-chain}

As \Cref{sec:exp-standard} illustrates, \bsqrmp{} and BSQR perform similarly on typical bases.
Even QRCP is often effective in practice despite its exponential worst-case bound, as also observed in earlier numerical studies~\cite{DrmacGugercin2016,Damle2026}.
We next construct a synthetic example in which both joint two-row selection and the row weights \eqref{eq:fixed-weights} play a crucial role.

Building on the path-graph difference matrix $D \in \R^{(k - 1) \times k}$, let $n = k + 2m$ with $m \ge 1$ and consider the $n \times k$ matrix
\[
 M = \begin{bmatrix} D \\ e_1^\top + e_k^\top \\ \mathbf{1}_m e_1^\top \\ \mathbf{1}_m e_k^\top \end{bmatrix} \in \R^{n \times k},
 \qquad
 D = \begin{bmatrix} 1 & -1 & & \\ & \ddots & \ddots & \\ & & 1 & -1 \end{bmatrix} \in \R^{(k - 1) \times k},
\]
where $\mathbf{1}_m \in \R^m$ is the all-ones vector.
Its rows consist of the $k - 1$ differences $d_i = e_i^\top - e_{i+1}^\top$, the sum $s = e_1^\top + e_k^\top$, and $m = (n - k) / 2$ copies each of $e_1^\top$ and $e_k^\top$.
A thin QR factorization $M = U R_0$ yields an orthonormal basis $U$ satisfying $U U_I^{-1} = M M_I^{-1}$ for every invertible $k$-row selection $I$, so $\|U_I^{-1}\|_2 = \|M M_I^{-1}\|_2$ and $\|U_I^{-1}\|_\F = \|M M_I^{-1}\|_\F$.

Because the $n - k$ copies of $e_1^\top$ and $e_k^\top$ give $s$, $e_1^\top$, and $e_k^\top$ squared row norms of order $1 / (n - k)$ in $U$, for large $n - k$ the first $k - 2$ BSQR steps select $k - 2$ of the difference rows $d_i$ (omitting one difference $d_j$).
We compare three choices for the final two pivots:
\begin{itemize}
 \item $\{d_j, s\}$: these two rows are orthogonal with the largest norms in the trailing block and give the unique maximum-volume submatrix ($|\det M_I| = 2$).
 However, $d_j$ is strongly coupled to the $k - 2$ already-selected differences, and writing $e_1^\top = (s + \sum_{i=1}^{k-1} d_i) / 2$ and $e_k^\top = (s - \sum_{i=1}^{k-1} d_i) / 2$ gives squared row norm $k / 4$ on every one of the $n - k$ copies of $e_1^\top$ and $e_k^\top$ in $M M_I^{-1}$, yielding $\|U_I^{-1}\|_\F^2 = k(n - k) / 4 + k$.
 \item $\{s, e_1^\top\}$ (or $\{s, e_k^\top\}$): this avoids $d_j$ and has $|\det M_I| = 1$, but expressing $e_k^\top = s - e_1^\top$ gives squared norm $2$ on the $(n - k) / 2$ copies of $e_k^\top$ and $1$ on the $(n - k) / 2$ copies of $e_1^\top$, yielding $\|U_I^{-1}\|_\F^2 = (3n + k) / 2 + 2$.
 \item $\{e_1^\top, e_k^\top\}$: this also has $|\det M_I| = 1$, keeps squared norm $1$ on all $n - k$ copies of $e_1^\top$ and $e_k^\top$, and confines the larger squared norm $k$ to the single omitted row $d_j = e_1^\top - e_k^\top - \sum_{i \ne j} d_i$, achieving $\|U_I^{-1}\|_\F^2 = n + k$.
\end{itemize}
Thus $\{e_1^\top, e_k^\top\}$ achieves the smallest Frobenius norm (scaling as $n + k$, compared with $(3n + k) / 2 + 2$ for $\{s, e_1^\top\}$ and $k(n - k) / 4 + k$ for $\{d_j, s\}$), even though $\{d_j, s\}$ has strictly larger volume.
These three choices also show why both the row weights and joint selection are needed.
Methods that ignore the coupling to the first $k - 2$ rows (QRCP, \bsqrmp{} with uniform weights, and global volume maximization) select $\{d_j, s\}$.
Sequential BSQR avoids $d_j$ through the denominator $1 + \alpha_i$ in \eqref{eq:bsqr-rule}, but because it selects one row at a time it greedily takes the larger remaining row $s$ followed by $e_1^\top$ or $e_k^\top$, missing $\{e_1^\top, e_k^\top\}$.
Only by combining the row weights \eqref{eq:fixed-weights} with joint two-row selection does \bsqrmp{} avoid both $d_j$ and $s$ to select $\{e_1^\top, e_k^\top\}$.

\begin{figure}[t]
 \centering
 \includegraphics[width=\linewidth]{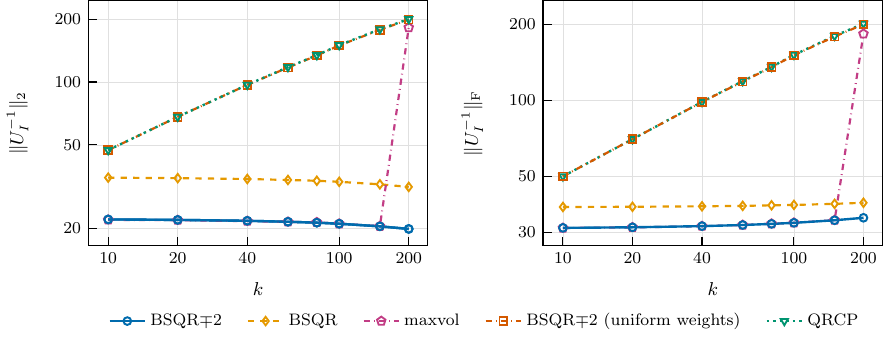}
 \caption{Path-difference example ($n = 1000$): median $\|U_I^{-1}\|_2$ (left) and $\|U_I^{-1}\|_\F$ (right) over $200$ perturbed instances at $\sigma = 0.01$.}
 \label{fig:chain-pivots}
\end{figure}

We test this example at $n = 1000$ for $k \in \{10, \allowbreak 20, \allowbreak 40, \allowbreak 60, \allowbreak 80, \allowbreak 100, \allowbreak 150, \allowbreak 200\}$, comparing \bsqrmp{}, BSQR, a variant of \bsqrmp{} replacing line~9 of \Cref{alg:optkrow} with uniform weights, maxvol, and QRCP.
For each $k$, we generate $200$ perturbed instances by orthonormalizing $\Lambda P U + (\sigma / \sqrt{n})\,G$ with random $\pm 1$ diagonal signs $\Lambda$, a uniform random permutation $P$, a standard Gaussian matrix $G$, and $\sigma = 0.01$.
As expected, \bsqrmp{}, BSQR, QRCP, and \bsqrmp{} with uniform weights follow the three predicted regimes across all $k$ (\Cref{fig:chain-pivots}).
For maxvol, both $\{e_1^\top, e_k^\top\}$ and $\{d_j, s\}$ are local one-swap fixed points (since every entry of $M M_I^{-1}$ for $\{e_1^\top, e_k^\top\}$ lies in $\{-1, 0, 1\}$), so the trials split between the two regimes depending on initialization, and the median jumps to the upper curve at $k = 200$ once $\{d_j, s\}$ is selected in more than half of the trials.

\subsection{Applications}
\label{sec:exp-apps}

Finally, we consider the numerical examples of~\cite{CortinovisKressner2026} and include \bsqrmp{} in the comparison.
Across these applications, \bsqrmp{} performs as well as the existing methods, with the advantage of stronger deterministic worst-case theoretical guarantees.
For all randomized methods, we report means over $100$ independent trials with $10\%$--$90\%$ error bars.

\begin{figure}[t]
 \centering
 \includegraphics[width=\linewidth]{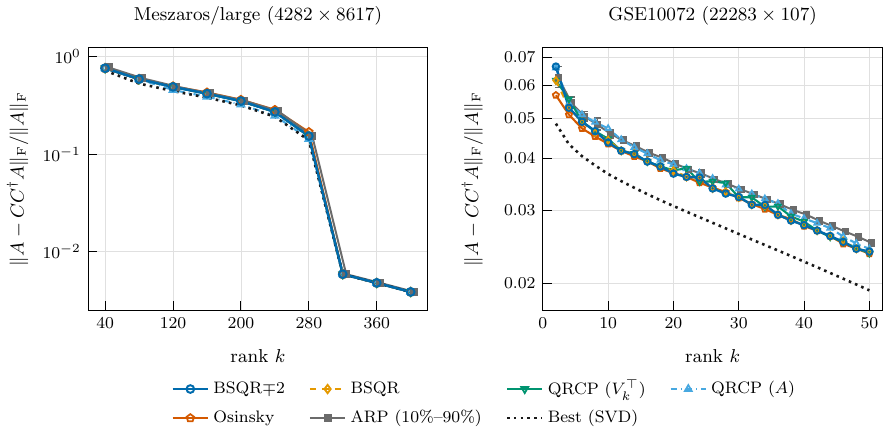}
 \caption{Relative Frobenius error for column subset selection on \mbox{\nolinkurl{Meszaros/large}} (left) and \texttt{GSE10072} (right), with ARP averaged over $100$ trials ($10\%$--$90\%$ error bars).}
 \label{fig:apps-cssp}
\end{figure}

\paragraph{Column subset selection.}
For column subset selection (\Cref{prop:cssp}), we consider the two test problems of~\cite[Sections~6.1--6.2]{CortinovisKressner2026}: the sparse matrix \nolinkurl{Meszaros/large} ($4282 \times 8617$) and the gene-expression matrix \texttt{GSE10072} ($22283 \times 107$).
We compare \bsqrmp{}, BSQR, QRCP on $V_k^\top$, and ARP (all using only $V_k$) against QRCP applied directly to $A$, Osinsky's algorithm~\cite{Osinsky2025} (using both $A$ and $V_k$), and the truncated SVD (\Cref{fig:apps-cssp}).
On \nolinkurl{Meszaros/large}, \bsqrmp{}, BSQR, and QRCP ($V_k^\top$) yield nearly identical Frobenius errors across all ranks, slightly outperforming ARP and Osinsky, while QRCP ($A$) stays closest to the truncated SVD over $k = 120, \ldots, 280$ before all methods match the optimal error for $k \ge 320$.
On \texttt{GSE10072}, Osinsky achieves the lowest Frobenius error overall, while \bsqrmp{} and BSQR closely match Osinsky and outperform both QRCP ($A$) and ARP for $k \ge 6$.
Relative spectral errors $\|A - C C^\dagger A\|_2 / \|A\|_2$ show the same overall pattern on both matrices.

\begin{figure}[t]
 \centering
 \includegraphics[width=\linewidth]{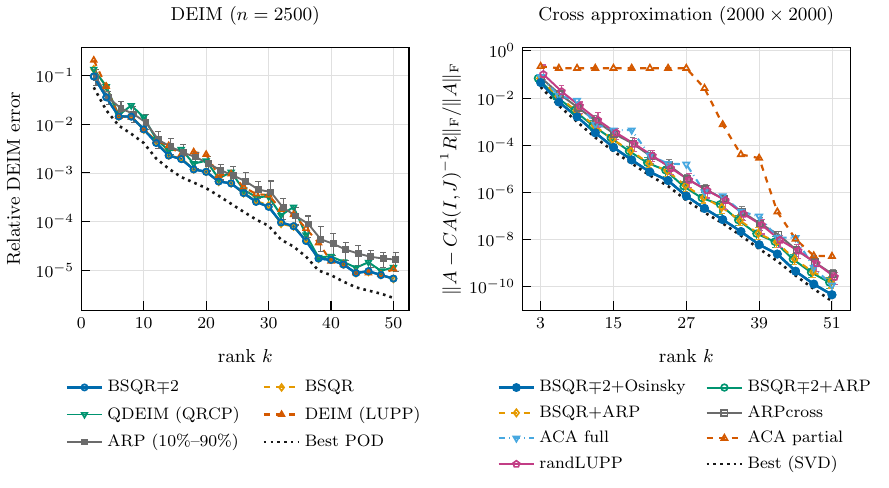}
 \caption{Average relative DEIM error on the parametric problem (left) and relative Frobenius cross-approximation error on the kernel matrix (right), with randomized methods averaged over $100$ trials ($10\%$--$90\%$ error bars).}
 \label{fig:apps-deim-cross}
\end{figure}

\paragraph{Discrete empirical interpolation.}
For DEIM (\Cref{prop:deim}), we consider the two-dimensional parametric function of~\cite[Section~6.3]{CortinovisKressner2026},
\[
 \begin{aligned}
  s(x, y; \mu_1, \mu_2)
  &= g(1 - x, 1 - y; \mu_1, \mu_2) + g(x, y; 1 - \mu_1, 1 - \mu_2) \\
  &\quad + g(x, 1 - y; 1 - \mu_1, \mu_2) + g(1 - x, y; \mu_1, 1 - \mu_2),
 \end{aligned}
\]
where $g(x, y; \mu_1, \mu_2) = \bigl((x - 0.99\mu_1 + 1)^2 + (y - 0.99\mu_2 + 1)^2 + 0.01\bigr)^{-1/2}$ for $(x, y), (\mu_1, \mu_2) \in [0, 1]^2$.
Discretizing $(x, y)$ on a $50 \times 50$ uniform grid ($n = 2500$), we form the rank-$k$ POD basis $V_k$ from a $12 \times 12$ equispaced training grid in $[0, 1]^2$ and evaluate the average relative DEIM error on an $11 \times 11$ test grid (\Cref{fig:apps-deim-cross}, left).
At $k = 2$ and $k = 4$, \bsqrmp{} improves substantially on BSQR, QDEIM~\cite{DrmacGugercin2016}, and DEIM~\cite{ChaturantabutSorensen2010}.
Across $k = 6, \ldots, 50$, \bsqrmp{} and BSQR perform very similarly, stay within a factor of $2.7$ of the best POD projection error throughout, and achieve lower error than QDEIM, DEIM, and ARP at almost every rank.
Moreover, \bsqrmp{} and BSQR keep $\|V_J^{-1}\|_2$ below $38$ across all ranks, while the mean for ARP grows from $73$ at $k = 2$ to $258$ at $k = 50$ ($90\%$ quantile up to $482$), reflecting the gap between fixed-$f$ and worst-case guarantees noted after \Cref{prop:deim}.

\paragraph{Cross approximation.}
For cross approximation (\Cref{alg:cross}), we test the $2000 \times 2000$ kernel matrix of~\cite[Section~6.4]{CortinovisKressner2026} given by
\[
 K(\alpha, \beta) = \exp\Bigl(-15\sqrt{\alpha^2 + \beta^2}\Bigr) + \exp\Bigl(-75\sqrt{(\alpha - 1)^2 + (\beta - 1)^2}\Bigr)
\]
at $2000$ random and $2000$ equispaced points in $[0, 1]$ (\Cref{fig:apps-deim-cross}, right).
We compare the $V_k$-based methods \bsqrmp{}+Osinsky, \bsqrmp{}+ARP, BSQR+ARP, and ARPcross against ACA partial and ACA full~\cite{Bebendorf2000}, randLUPP~\cite{DongMartinsson2023} (all operating directly on $A$ without a precomputed $V_k$), and the truncated SVD.
In the relative Frobenius norm, \bsqrmp{}+Osinsky stays closest to the truncated SVD at every rank, within a factor of $2.0$ of optimal.
Among the $\mathcal O\bigl((m + n)k^2\bigr)$ methods, replacing the first ARP step of ARPcross with deterministic column selection roughly halves the mean Frobenius error at moderate and larger ranks, while ACA full decays unevenly at intermediate ranks and ACA partial stagnates up to $k = 27$ before dropping sharply.
Relative spectral errors $\|A - C A(I, J)^{-1} R\|_2 / \|A\|_2$ follow the same ordering.
Given $V_k$ at $k = 51$, the $\mathcal O\bigl((m + n)k^2\bigr)$ selection times are $51.9$, $50.5$, and $72.2$ ms for ARPcross, BSQR+ARP, and \bsqrmp{}+ARP, compared with $1.14$ s for the $\mathcal O(mnk)$ row selection of \bsqrmp{}+Osinsky.

\section{Conclusions}
\label{sec:conclusions}

We have presented two complementary improvements to the inverse-norm guarantees of Bischof--Stewart pivoted QR: a refined spectral-norm analysis of BSQR itself (\Cref{thm:bsqr-refined}), and \bsqrmp{} (\Cref{alg:optkrow}), which replaces only the final two greedy pivots with a weighted two-row streaming selection (using orthogonal complementation for $k > n / 2$) to tighten both the spectral- and Frobenius-norm bounds in $\mathcal O(nk^2)$ operations (\Cref{thm:main}).
These guarantees carry over directly to column subset selection, DEIM, strong rank-revealing QR, CUR, and cross approximation.
Numerically, \bsqrmp{} matches or improves upon BSQR at negligible overhead and performs comparably to existing methods across standard bases and applications.

A natural next question is whether an efficient selection rule for $p \ge 3$ rows could yield a larger reduction by replacing the last $p$ greedy pivots.
It also remains open whether a deterministic $\mathcal O(nk^2)$ pivoting algorithm without row exchanges can reduce the leading constant in $\sqrt{k(n - k)}$.

\phantomsection
\section*{Reproducibility Statement}
\label{sec:reproducibility}
\addcontentsline{toc}{section}{Reproducibility Statement}
All numerical experiments were run in MATLAB R2025a on an $8$-core allocation of an AMD EPYC 9554 processor.
The source code and data reproducing \Cref{fig:standard-bases,fig:chain-pivots,fig:apps-cssp,fig:apps-deim-cross} and \Cref{tab:runtime} are available in the \texttt{papers/bsqrmp2} directory of {\def\UrlBreaks{\do\/\do-\do.}\url{https://github.com/bonans/submatsel}}, which provides implementations of \Cref{alg:opt2row,alg:optkrow,alg:cross}, the graph-incidence and path-difference generators, Osinsky's algorithm, adaptations of maxvol from TT-Toolbox ({\def\UrlBreaks{\do\/\do-\do.}\url{https://github.com/oseledets/TT-Toolbox}}), BSQR from {\def\UrlBreaks{\do\/\do-\do.}\url{https://github.com/asdamle/BischofStewartQR}}, and ARP together with the application examples and baselines from {\def\UrlBreaks{\do\/\do-\do.}\url{https://github.com/Alice94/ARP}}~\cite{CortinovisKressner2026}.

\section*{AI Usage Statement and Acknowledgments}
\addcontentsline{toc}{section}{AI Usage Statement and Acknowledgments}
Building on~\cite{Sun2026opt2}, the initial theoretical results on combining BSQR with two-row selection were developed through human--AI interaction using Google Gemini 4 Carbon within Google Antigravity.
Further simplifications, reformulations, and refinements of the analysis were assisted by Google Gemini 4 Neon (within Google Antigravity) and OpenAI ChatGPT (GPT-6.3 Astra).
Gemini 4 Neon also implemented the numerical experiments and prepared the figures.
The manuscript was written by the author, with Gemini 4 Neon and GPT-6.3 Astra assisting with editing, proofreading, and discussions of the exposition.
The author verified all results and assumes full responsibility for the manuscript.

The author gratefully acknowledges Google for providing access to Gemini models through the Gemini for Science program ({\def\UrlBreaks{\do\/\do-\do.}\url{https://ai.google/gemini-for-science/}}).

\addcontentsline{toc}{section}{References}
\bibliographystyle{abbrvurl}
\bibliography{references}
\end{document}